\documentclass[11pt,a4paper,reqno]{amsart}
\usepackage[T1]{fontenc}
\usepackage{lmodern}
\usepackage{amssymb,mathtools}
\usepackage{enumitem}
\usepackage{xcolor}
\usepackage[unicode,bookmarksnumbered,colorlinks,allcolors=black,linkcolor=blue,citecolor=blue,urlcolor=blue]{hyperref}
\allowdisplaybreaks[2]
\numberwithin{equation}{section}
\newtheorem{theorem}{Theorem}[section]
\newtheorem*{maintheorem}{Main Theorem}
\newtheorem{keytheorem}{Theorem}

\newtheorem{lemma}[theorem]{Lemma}
\newtheorem{proposition}[theorem]{Proposition}
\newtheorem{corollary}[theorem]{Corollary}

\newtheorem*{unnumberedcorollary}{Corollary}
\theoremstyle{definition}

\newtheorem{remark}[theorem]{Remark}

\hypersetup{pdftitle={Hausdorff dimension of graphs of Weierstrass-type functions},
            pdfauthor={Peizhi Liu}}
\title[Graphs of Weierstrass-type functions]{Hausdorff dimension of graphs of Weierstrass-type functions}
\author{Peizhi Liu}
\address{School of Mathematics and Statistics, Nanjing University of Science and Technology,
  Nanjing 210094, China}
\email{liupeizhi@njust.edu.cn}

\date{}
\begin{document}

\begin{abstract}
Let $\phi\colon\mathbb R\to\mathbb R$ be real analytic of period one.
For every real $b>1$ and $b^{-1}<\lambda<1$, we prove that the graph of
\[
W(x)=\sum_{n=0}^{\infty}\lambda^n\phi(b^nx)
\]
has Hausdorff dimension
$2+\log_b\lambda$ on every interval of positive length unless $W$ is real
analytic. In the analytic case $W$ is globally Lipschitz and the dimension
is one. On every bounded interval $I$ of positive length, the image of normalized Lebesgue measure on $I$ under $x\mapsto(x,W(x))$ is exact dimensional, with dimension equal to that of the graph.
For fixed $b$ and nonconstant $\phi$, $W$ is real analytic for only finitely many $\lambda\in(b^{-1},1)$.
\end{abstract}
\maketitle

\section{Introduction}

We study the Hausdorff dimension of the graph of the Weierstrass-type function
\begin{equation}\label{eq:weierstrass}
 W(x)=W^\phi_{\lambda,b}(x)=\sum_{n=0}^\infty\lambda^n\phi(b^nx),
 \qquad x\in\mathbb R,
\end{equation}
where $b>1$, $b^{-1}<\lambda<1$, and $\phi\colon\mathbb R\to\mathbb R$
is real analytic of period one.

Put $\alpha=-\log_b\lambda$ and $D=2-\alpha$. Since $W$ is
$\alpha$-H\"older continuous, its graph has Hausdorff dimension at most $D$.
For $\phi(x)=\cos(2\pi x)$, Mandelbrot~\cite{mandelbrot1977} conjectured
that the graph attains this bound (see also Mauldin and
Williams~\cite[p.~794]{mauldinwilliams1986}). Shen~\cite{shen2018} proved
the conjecture for integer bases.
Iuzhakov~\cite[Theorem~1.1]{iuzhakov2026} gave an AI-assisted proof, formalized in
Lean~4, of the dimension formula for Weierstrass cosine graphs with arbitrary
prescribed phases for real bases. 
For a fixed real analytic periodic function $\phi$, cancellation in
\eqref{eq:weierstrass} can give a graph of dimension one. For integer $b$,
Ren and Shen~\cite{renshen2021} showed that the graph has dimension $D$
unless $W$ is real analytic. For fixed $b$ and nonconstant $\phi$, the
analytic alternative occurs for only finitely many $\lambda$.
 Their proof uses the circle endomorphism
$x+\mathbb Z\mapsto bx+\mathbb Z$, which is defined only for integer $b$.
We prove that the same dichotomy holds for every real $b>1$
and determine the almost sure local
dimension of the natural graph measure in both cases.

For each interval $I$ of positive length, let $\Gamma_I=\{(x,W(x)):x\in I\}$.
When $I$ is bounded, let $\nu_I$ be the image of normalized Lebesgue
measure on $I$ under $x\mapsto(x,W(x))$.
A measure $\nu$ is exact dimensional of dimension $s$ if $\lim_{r\downarrow0}\log\nu(B(z,r))/\log r=s$ for $\nu$-almost every $z$.

\begin{maintheorem}
Suppose $b>1$, $b^{-1}<\lambda<1$, and $\phi$ is real analytic of period one.
Then exactly one of the following holds.
\begin{enumerate}[label=\textup{(\roman*)},leftmargin=*]
\item $W$ is real analytic and globally Lipschitz. In this case $\dim_H\Gamma_I=1$ for every interval $I$ of positive length.
\item $\dim_H\Gamma_I=2+\log_b\lambda$ for every interval $I$ of positive length.
\end{enumerate}
For fixed $b$ and nonconstant $\phi$, alternative \textup{(i)} holds for
only finitely many $\lambda\in(b^{-1},1)$. In either case, for every bounded
interval $I$ of positive length, $\nu_I$ is exact dimensional of dimension $\dim_H\Gamma_I$.
\end{maintheorem}

\subsection*{Historical remarks}

Weierstrass introduced the cosine case
$\phi(x)=\cos(2\pi x)$ as an example of a continuous nowhere differentiable
function. Hardy~\cite{hardy1916} proved that this series is nowhere differentiable for every real $b>1$ and $b^{-1}<\lambda<1$.

Besicovitch and Ursell~\cite{besicovitchursell1937} proved that the graph of $\sum_n b_n^{-\alpha}\operatorname{dist}(b_n x,\mathbb Z)$ has Hausdorff dimension $2-\alpha$ for frequencies
satisfying $b_{n+1}/b_n\to\infty$ and $\log b_{n+1}/\log b_n\to1$.
For geometric
frequencies $b^n$, the Fourier criterion of Kaplan, Mallet-Paret and
Yorke~\cite{kaplan1984} implies that, for real analytic $\phi$,
either $W$ is $C^1$ or its graph has box dimension $D$.
Rezakhanlou~\cite{rezakhanlou1988} obtained packing dimension $D$ for
the cosine series with integer $b$. For every real $b>1$ and every
Lipschitz periodic function $\phi$, Hu and Lau~\cite{hulau1993} proved
that if $W$ is not Lipschitz, then its graph has packing and box
dimensions equal to $D$.

Mauldin and Williams~\cite{mauldinwilliams1986} considered the series $\sum_{n\ge0}\lambda^n\phi(b^nx+\theta_n)$.
For fixed $0<\alpha<1$ and nonconstant periodic $\phi\in C^1$, their Cantor set construction gives a lower bound of $2-\alpha-C_{\alpha,\phi}/\log b$ for the Hausdorff dimension of the graph when $\lambda=b^{-\alpha}$ and $b$ is sufficiently large, for every sequence of phases. For each fixed real $b>1$, $b^{-1}<\lambda<1$, and nonconstant real analytic $\phi$ of period one, Hunt~\cite{hunt1998} proved by an energy estimate that the graph has Hausdorff dimension $D$ almost surely when the $\theta_n$ are independent and uniform on $[0,1]$.

For the classical cosine series with integer $b\ge2$, Przytycki and
Urba\'nski~\cite{przytyckiurbanski1989} proved that the Hausdorff
dimension is strictly greater than one. Ledrappier~\cite{ledrappier1992}
proved exact dimensionality of the graph measure for $b=2$ and expressed its dimension in terms of the dimension of its projections onto the vertical axis along the foliations determined by the inverse branches.
As Bara\'nski, B\'ar\'any and Romanowska~\cite{baranskibaranyromanowska2014}
observed, his argument extends to all integer $b\ge2$ for continuous
piecewise $C^2$ periodic functions $\phi$. For the cosine series they used transversality to obtain $\dim_H\Gamma_{[0,1]}=D$ for every $\lambda\in(\lambda_b,1)$ and for Lebesgue-almost every $\lambda\in(\widetilde\lambda_b,1)$, where $b^{-1}<\widetilde\lambda_b<\lambda_b<1$. Keller~\cite{keller2017} gave a proof using telescoping sums for $\lambda$ sufficiently close to one. 

For integer $b$, if $g$ is a nonconstant real analytic function of period one and $\phi(x)=g(x)-\lambda g(bx)$, the series telescopes to $W=g$. Using Tsujii's work on solenoidal
attractors~\cite{tsujii2001}, Bara\'nski, B\'ar\'any and
Romanowska~\cite{baranskibaranyromanowska2014} proved that for each fixed $(b,\lambda)$ the graph has Hausdorff dimension $D$ for every $\phi$ in an open dense subset of $C^3(\mathbb R/\mathbb Z)$.
Shen~\cite[Theorem~1.1]{shen2018} proved that for each nonconstant $C^2$ periodic function $\phi$ and each integer $b\ge2$ there is a constant $K_0(b,\phi)>1$ such that the graph has Hausdorff dimension $D$ whenever $1<b\lambda<K_0(b,\phi)$.
For integer $b\ge2$ and real analytic $\phi$, Ren and Shen~\cite{renshen2021} used entropy
estimates for projections to prove that either $W$ is real analytic or
its graph and its natural graph measure both have Hausdorff dimension $D$.
Li, Pan, Tong and Xu~\cite[Theorem~F]{lipantongxu2026}
subsequently proved that for integer $b\ge2$, $b^{-1}<\lambda<1$, and periodic $\phi$ of class $C^r$, $r>1$, either $W$ is $C^r$
or its graph has Hausdorff and box dimensions equal to $D$.

\subsection*{Organization}
In Section~\ref{sec:realregularity} we give a Fourier criterion for the
analyticity of \(W\) and normalize the Fourier support of the generator
in the nonanalytic case. Section~\ref{phys:chapter} reduces the
dimension problem to estimating how much time bilateral increments
spend near zero. For transcendental \(b\), we use the independence of
the phases (Section~\ref{tr:section}). For algebraic \(b\), we use
conditional slope measures when all conjugates have modulus at least
one (Section~\ref{jet:section}) and phase translations when some
conjugate has modulus less than one (Section~\ref{conj:section}).
Appendices~\ref{app:measures} and~\ref{app:haar} contain the projection
estimates and results on Haar measure used in the algebraic case.

\section{Analyticity and Fourier support}\label{sec:realregularity}

Fix $b>1$ and $b^{-1}<\lambda<1$, and write \(W=W^\phi=W^\phi_{\lambda,b}\).
Let $\mathbb N=\{1,2,\ldots\}$, $\mathbb N_0=\mathbb N\cup\{0\}$
and $\mathbf e(t)=\exp(2\pi it)$. For a continuous function $g$ of period
one, write $\widehat g(k)=\int_0^1g(x)\mathbf e(-kx)\,dx$ for its
$k$th Fourier coefficient and let
$\mathcal A(g)=\{k\in\mathbb Z\setminus\{0\}:\widehat g(k)\ne0\}$.
Since $\phi$ is real analytic, its coefficients $a_k=\widehat\phi(k)$
satisfy $|a_k|\le Me^{-\rho|k|}$ for some $M,\rho>0$.
Put 
\[
\mathcal Q=\{\min(kb^{\mathbb Z}\cap\mathbb N):k\in\mathbb N\}.
\]
For real analytic $g\colon\mathbb R\to\mathbb R$ of period one and
$q\in\mathcal Q$, put
\[
 C_g(q)=\sum_{\substack{n\ge0\\qb^n\in\mathbb N}}
                 \lambda^{-n}\widehat g(qb^n).
\]
The exponential decay of $\widehat g(k)$ gives absolute convergence. For every $C^1$ function $g$ of period one, put
\[
 B_g(x)=\sum_{j\in\mathbb Z}\lambda^j\bigl(g(b^jx)-g(0)\bigr),
 \qquad R_g(x)=\sum_{j<0}\lambda^j\bigl(g(b^jx)-g(0)\bigr).
\]
For the function $g-g(0)$, the bilateral series of Kaplan, Mallet-Paret
and Yorke~\cite{kaplan1984} is $B_g$.

\begin{theorem}\label{thm:realregularity}
Let $\phi\colon\mathbb R\to\mathbb R$ be real analytic of period one.
Then the following conditions are equivalent.
\begin{enumerate}[label=\textup{(\roman*)},leftmargin=*]
\item
$W$ is real analytic.
\item
$W$ is globally Lipschitz.
\item
$|W(t)-W(0)|=O(|t|)$ as $t\to0$.
\item
There exist an integer $m\ge1$ and a real analytic function $h$ of
period one such that
\[
 \phi(x)=h(x)-\lambda^m h(b^m x).
\]
In this case
\[
W(x)=\sum_{n=0}^{m-1}\lambda^n h(b^nx).
\]
\end{enumerate}
\end{theorem}

\subsection{A Fourier criterion for analyticity}\label{sec:fourier-criterion}

\begin{lemma}\label{lem:rigid-orbit}
The following conditions are equivalent.
\[
 W^\phi\text{ is real analytic},\qquad B_\phi\equiv0,\qquad
 C_\phi(q)=0\text{ for every }q\in\mathcal Q.
\]
\end{lemma}

The equivalence of the last two conditions follows from
\cite[Proposition~2.2]{kaplan1984} applied to $\phi-\phi(0)$. When $b$ is an integer,
$\mathcal Q=\{q\in\mathbb N:b\nmid q\}$. The corresponding Fourier
criterion appears in Bousch and Heurteaux~\cite{bouschheurteaux2000}
for $\lambda=b^{-1/2}$ and in Ren and Shen~\cite[Proposition~6.1]{renshen2024}
for $b^{-1}<\lambda<1$.

\begin{proof}
Since $\phi$ is real analytic, write
$\phi(t)-\phi(0)=\sum_{m\ge1}c_mt^m$ for $|t|<r$, with $r>0$.
We may interchange the sums to obtain
\[
 R_\phi(x)
 =\sum_{n\ge1}\lambda^{-n}\bigl(\phi(b^{-n}x)-\phi(0)\bigr)
 =\sum_{m\ge1}\frac{c_m}{\lambda b^m-1}x^m.
\]
Thus $R_\phi$ is real analytic on $(-r,r)$. Iterating the identity
\[
 R_\phi(bx)=\lambda^{-1}\bigl(R_\phi(x)+\phi(x)-\phi(0)\bigr)
\]
gives real analyticity on $(-b^nr,b^nr)$ for every $n\ge0$, and hence
on $\mathbb R$. The mean value theorem gives
\[
 \operatorname{Lip}(R_\phi)
 \le \|\phi'\|_\infty\sum_{n\ge1}(b\lambda)^{-n}
 =\frac{\|\phi'\|_\infty}{b\lambda-1}.
\]
By the definition of $R_\phi$ and the change of index $j\mapsto j+1$ in
$B_\phi(bx)$,
\begin{equation}\label{eq:bilateral-origin}
 B_\phi=W-W(0)+R_\phi,\qquad B_\phi(bx)=\lambda^{-1}B_\phi(x).
\end{equation}
The Lipschitz bound and $R_\phi(0)=0$ give
$\lambda^{-n}R_\phi(b^{-n}x)=O(|x|(b\lambda)^{-n})$. Hence
\begin{equation}\label{eq:origin-limit}
 B_\phi(x)=\lim_{n\to\infty}\lambda^{-n}\bigl(W(b^{-n}x)-W(0)\bigr).
\end{equation}
If $W$ is real analytic, then $W(t)-W(0)=O(|t|)$ as $t\to0$, so this
limit is zero. Conversely, if $B_\phi\equiv0$, then
$W=W(0)-R_\phi$ is real analytic.

To express $B_\phi$ in terms of the sums $C_\phi(q)$, expand $\phi$ in its
Fourier series,
\[
B_\phi(x)=\sum_{j\in\mathbb Z}\sum_{k\in\mathbb Z}
\lambda^j a_k\bigl(\mathbf e(kb^jx)-1\bigr).
\]
Writing each $k\in\mathbb N$ as $k=qb^n$ with $q\in\mathcal Q$ and $n\in\mathbb N_0$ and setting $\ell=j+n$,
we sum over $q$ and use $a_{-k}=\overline{a_k}$ to obtain
\begin{equation}\label{eq:bilateral-orbits}
 B_\phi(x)=2\operatorname{Re}\sum_{q\in\mathcal Q}C_\phi(q)\sum_{j\in\mathbb Z}
       \lambda^j\bigl(\mathbf e(qb^jx)-1\bigr).
\end{equation}
Since $q'b^j=q$ with $q,q'\in\mathcal Q$
forces $q'=q$ and $j=0$,
termwise averaging gives
\[
 \lim_{T\to\infty}\frac1{2T}\int_{-T}^T
 [B_\phi(x+u)-B_\phi(x)]\mathbf e(-qx)\,dx
 =C_\phi(q)\bigl(\mathbf e(qu)-1\bigr).
\]
If $B_\phi\equiv0$, taking $u=1/(2q)$ gives $C_\phi(q)=0$ for every
$q\in\mathcal Q$. The converse follows from \eqref{eq:bilateral-orbits}.
\end{proof}

\begin{proof}[Proof of Theorem~\ref{thm:realregularity}]
Both \textup{(i)} and \textup{(ii)} imply \textup{(iii)}.

Assume \textup{(iii)}. For each fixed $x$ we have
$\lambda^{-n}|W(b^{-n}x)-W(0)|=O(|x|(b\lambda)^{-n})$.
Thus \eqref{eq:origin-limit} gives $B_\phi\equiv0$, and
Lemma~\ref{lem:rigid-orbit} gives $C_\phi(q)=0$ for every $q\in\mathcal Q$.

If $b^n\notin\mathbb Q$ for every $n\in\mathbb N$, then
$\mathcal Q=\mathbb N$ and $a_q=C_\phi(q)=0$ for every $q\ge1$.
By conjugate symmetry, $\phi$ is constant. Hence \textup{(iv)} holds with $m=1$ and
$h=\phi/(1-\lambda)$.

Otherwise let $m$ be the least positive integer with $b^m\in\mathbb Q$.
Write $Q=b^m=A/B$ in lowest terms.
Set
\[
 \widehat h(0)=\frac{a_0}{1-\lambda^m},\qquad
 \widehat h(k)=-\sum_{\substack{t\ge1\\B^t\mid k}}
                 \lambda^{-mt}a_{kQ^t}\quad(k\in\mathbb Z\setminus\{0\}).
\]
For $k\ne0$, the bound $|a_j|\le Me^{-\rho|j|}$ gives
\[
 |\widehat h(k)|\le M e^{-\rho|k|/2}\sum_{t\ge1}\lambda^{-mt}e^{-\rho Q^t/2}.
\]
The series on the right converges, and $\widehat h(-k)=\overline{\widehat h(k)}$.
Thus these coefficients define a real-valued real analytic function $h$ of period one.
Since $\widehat h(k)=0$ when $B\nmid k$, the frequencies of $h(Q\,\cdot)$ lie in
$QB\mathbb Z=A\mathbb Z$.

Fix $k\in\mathbb N$. If $A\mid k$, then $k/Q=B(k/A)\in\mathbb N$ and
for each $t\in\mathbb N_0$, $B^{t+1}\mid k/Q$ if and only if $B^t\mid k$. Separating the first term
in the series for $\widehat h(k/Q)$ gives
\[
 \lambda^m\widehat h(k/Q)=-a_k+\widehat h(k).
\]
If $A\nmid k$, then $h(Q\,\cdot)$ has zero coefficient at $k$.
Since $\{n\in\mathbb Z:b^n\in\mathbb Q\}=m\mathbb Z$ and $k/Q^t\notin\mathbb Z$
for every $t\in\mathbb N$, we have $k=\min(kb^{\mathbb Z}\cap\mathbb N)$. Hence
$0=C_\phi(k)=a_k-\widehat h(k)$. In either case the $k$th Fourier
coefficient of $h-\lambda^m h(Q\,\cdot)$ is $a_k$. Conjugation gives the same equality for $k<0$, and
$(1-\lambda^m)\widehat h(0)=a_0$. Hence $\phi=h-\lambda^m h(Q\,\cdot)$.

Conversely, under \textup{(iv)} the series telescopes to
\[
 W(x)=\sum_{n\ge0}\lambda^n h(b^nx)-\sum_{n\ge m}\lambda^n h(b^nx)
     =\sum_{n=0}^{m-1}\lambda^n h(b^nx).
\]
Since $h$ is real analytic and periodic, this finite sum is real analytic
and has bounded derivative.
\end{proof}

\begin{proof}[Proof of the finiteness assertion in the Main Theorem]
Fix $b>1$ and a nonconstant $\phi$. Choose $k\ge1$ with $a_k\ne0$,
and write $k=qb^\ell$ with $q\in\mathcal Q$ and $\ell\in\mathbb N_0$.
Since $|a_{qb^n}|\le Me^{-\rho q b^n}$ whenever $qb^n\in\mathbb N$, the function
\[
 P_q(z)=\sum_{\substack{n\ge0\\qb^n\in\mathbb N}}a_{qb^n}z^n
\]
is entire and has
only finitely many zeros in $[1,b]$. By Lemma~\ref{lem:rigid-orbit},
if $W^\phi$ is real analytic, then $C_\phi(q)=P_q(\lambda^{-1})=0$.
Since $\lambda^{-1}\in(1,b)$, there are only finitely many such $\lambda$.
\end{proof}

\subsection{Normalization of the Fourier support}

We say that \(f\) has \emph{normalized Fourier support} with respect to \(b\) if
\[
 \gcd\mathcal A(f)=1,\qquad
 \mathcal A(f)\cap b^j\mathcal A(f)=\varnothing\quad(j=1,2,\ldots).
\]

\begin{proposition}\label{prop:normalform}
If $W^\phi$ is not real analytic, then
\[
 W^\phi(x)=W^f(d x)+H(x)
\]
for an integer $d\ge1$, a globally Lipschitz real analytic function
$H$, and a nonconstant real analytic function $f$ of period one
with normalized Fourier support.
\end{proposition}

\begin{proof}
For $q\in\mathcal Q$ put $\widehat\psi(q)=C_\phi(q)$ and
$\widehat\psi(-q)=\overline{C_\phi(q)}$. Set $\widehat\psi(k)=0$
for $k\notin\mathcal Q\cup(-\mathcal Q)$. The estimate
\[
 |\widehat\psi(q)|\le Me^{-\rho q/2}
 \sum_{n\ge0}\lambda^{-n}e^{-\rho b^n/2}
\]
shows that these coefficients define a real analytic function $\psi$ of period one with mean zero.
By construction $C_\psi(q)=\widehat\psi(q)=C_\phi(q)$ for every $q\in\mathcal Q$.
Applying Lemma~\ref{lem:rigid-orbit} and Theorem~\ref{thm:realregularity}
to $\phi-\psi$, we conclude that $H=W^{\phi-\psi}$ is real analytic
and globally Lipschitz.

By Lemma~\ref{lem:rigid-orbit}, $C_\phi(q)\ne0$ for some $q\in\mathcal Q$,
so $\mathcal A(\psi)$ is nonempty. Put $d=\gcd\mathcal A(\psi)$ and
$f(x)=\psi(x/d)$. Then $f$ has period one, $\mathcal A(f)=d^{-1}\mathcal A(\psi)$
and $\gcd\mathcal A(f)=1$. Since \(\mathcal A(\psi)\subset\mathcal Q\cup(-\mathcal Q)\),
no two elements of \(\mathcal A(f)\) have ratio \(b^j\) for \(j\ge1\).
Thus \(f\) has normalized Fourier support.
Finally $W^\phi=W^\psi+H$ and $W^\psi(x)=W^f(dx)$.
\end{proof}

\begin{remark}\label{rem:normalform-graphs}
Let $d,f,H$ be as in Proposition~\ref{prop:normalform}. We write
$\Gamma_I^g$ and, for bounded $I$, $\nu_I^g$ for the graph and graph measure associated with the generator $g$. The bi-Lipschitz
map $T(x,y)=(dx,y-H(x))$ sends the graph of $W^\phi$ over any interval $I$ of positive length onto that
of $W^f$ over $dI$, so the two graphs have the same Hausdorff dimension.
For bounded $I$, $x\mapsto dx$ sends normalized Lebesgue measure on $I$ to normalized
Lebesgue measure on $dI$, so $T_*\nu_I^\phi=\nu_{dI}^f$.
The lower and upper local dimensions of $\nu_I^\phi$
at $z$ agree with the respective local dimensions of $\nu_{dI}^f$ at $Tz$
for every $z\in\operatorname{supp}\nu_I^\phi$.
\end{remark}

\section[Bilateral increments and graph dimension]{Bilateral increments and graph dimension}\label{phys:chapter}

\subsection{Bilateral increments and local dimension}\label{phys:magnifications}

Fix \(b>1\), \(b^{-1}<\lambda<1\) and a \(C^1\) function \(\phi\) of
period one. Write \(W=W^\phi\), \(\alpha=-\log_b\lambda\) and \(D=2-\alpha\).
Since \(B_\phi-W\) is Lipschitz by \eqref{eq:bilateral-origin},
\(\nu_I\) and the graph measure \(\widetilde\nu_I\) of \(B_\phi\)
have the same local dimensions at corresponding points.
We may therefore work with \(B_\phi\).

To estimate the mass of a square centred at \((t,B_\phi(t))\), we
study the increments \(B_\phi(t+u)-B_\phi(t)\). By periodicity of
\(\phi\), these depend on \(t\) only through the phases
\(b^jt\bmod 1\), \(j\in\mathbb Z\).
With \(\mathbb T=\mathbb R/\mathbb Z\), put
\[
 \mathbf q_b(t)=(b^jt\bmod1)_{j\in\mathbb Z},\qquad
 K_b=\overline{\mathbf q_b(\mathbb R)}\subset\mathbb T^{\mathbb Z}.
\]
For \(z\in\mathbb T^{\mathbb Z}\) define the \emph{bilateral increment}
\begin{equation}\label{tr:definc}
 \Delta_z^\phi(u)=\sum_{j\in\mathbb Z}\lambda^j
 \bigl(\phi(z_j+b^ju)-\phi(z_j)\bigr),\qquad u\in\mathbb R,
\end{equation}
with locally uniform convergence in \((z,u)\).
Writing \(\Delta_z=\Delta_z^\phi\), we have \(\Delta_0=B_\phi\) and
\begin{equation}\label{phys:comparison}
 B_\phi(t+u)-B_\phi(t)=\Delta_{\mathbf q_b(t)}(u)
 \qquad(t,u\in\mathbb R).
\end{equation}
By compactness of \(K_b\) and continuity of \(z\mapsto\Delta_z\),
\(\{\Delta_z:z\in K_b\}\) is the closure of
\(\{B_\phi(t+\cdot)-B_\phi(t):t\in\mathbb R\}\) in \(C_{\mathrm{loc}}(\mathbb R)\).

For \(z\in K_b\), let \(\mu_z^\phi\) be the image of normalized Lebesgue
measure on \([-1,1]\) under \(\Delta_z^\phi\). The proportion of time
that \(\Delta_z^\phi\) spends in \([-r,r]\) is
\[
 \mu_z^\phi([-r,r])=\tfrac12
 \big|\{u\in[-1,1]:|\Delta_z^\phi(u)|\le r\}\big|.
\]
For \(x\in\operatorname{int}I\) and all sufficiently large \(n\), the
change of variables \(y=x+b^{-n}u\) gives, by \eqref{eq:bilateral-origin}
and \eqref{phys:comparison},
\begin{equation}\label{phys:square-occupation}
 \widetilde\nu_I\bigl((x,B_\phi(x))+[-b^{-n},b^{-n}]^2\bigr)
 =\frac{2b^{-n}}{|I|}\,
 \mu_{\mathbf q_b(b^nx)}^\phi\bigl([-(b\lambda)^{-n},(b\lambda)^{-n}]\bigr).
\end{equation}
Computing the lower local dimension along these squares yields
\[
 \underline{\dim}_{\mathrm{loc}}\nu_I(x,W(x))
 =1+(1-\alpha)\liminf_{n\to\infty}
 \frac{-\log\mu_{\mathbf q_b(b^nx)}^\phi
 \bigl([-(b\lambda)^{-n},(b\lambda)^{-n}]\bigr)}{n\log(b\lambda)}.
\]
We therefore seek upper bounds on the occupation time
\(\mu_z^\phi([-r,r])\) as \(r\downarrow0\).

\subsection{The occupation theorem}\label{phys:occupation}

For \(h>0\), a bound of the form
\[
 \mu_z^\phi([-r,r])\le r^h
\]
holding uniformly in \(z\in K_b\) for all sufficiently small \(r\)
would immediately give
\(\underline{\dim}_{\mathrm{loc}}\nu_I(x,W(x))\ge 1+(1-\alpha)h\)
for every \(x\in\operatorname{int}I\).
How much uniformity in \(z\) is needed for an almost-everywhere conclusion?

For Lebesgue-almost every \(x\), the phases \(\mathbf q_b(b^nx)\) are
equidistributed with respect to Haar probability \(m_b\) on \(K_b\)
(Lemma~\ref{phys:orbit-average}). This suggests allowing a small
exceptional set of phases. Theorem~\ref{phys:main} shows that this set
may depend on \(r\), provided its \(m_b\)-measure tends to zero as
\(r\downarrow0\).

For \(0<s\le1\) write \(\mathsf{Occ}_s(\phi;b,\lambda)\) if
\[
 \lim_{r\downarrow0}m_b\{z:\mu_z^\phi([-r,r])>r^h\}=0
 \qquad(0<h<s).
\]

\begin{keytheorem}\label{phys:main}
Let \(b>1\), \(b^{-1}<\lambda<1\), and let \(\phi\colon\mathbb R\to\mathbb R\) be \(C^1\) of period one.
If \(\mathsf{Occ}_s(\phi;b,\lambda)\) holds for some \(0<s\le1\),
then for every bounded interval \(I\) of positive length,
\[
 \liminf_{r\downarrow0}\frac{\log\nu_I(B(z,r))}{\log r}
 \ge 1+(1-\alpha)s\qquad\text{for \(\nu_I\)-almost every \(z\).}
\]
If \(s=1\), then \(\nu_I\) is exact dimensional of dimension \(D\) on
every such \(I\), and \(\dim_H\Gamma_I=D\) on every interval \(I\) of
positive length.
\end{keytheorem}

The lower bound in Theorem~\ref{phys:main} parallels Ledrappier's
formula for integer \(b\) and continuous piecewise \(C^2\) generators
\cite[Theorem~3.1]{renshen2021},
\[
 \dim_H\nu_{[0,1)}=1+(1-\alpha)t.
\]
Here \(t\) is the almost sure dimension of the projection of
\(\nu_{[0,1)}\) onto the vertical axis along the foliation determined
by independently and uniformly chosen inverse branches.
For arbitrary real \(b>1\), the occupation exponent \(s\) plays the
role of \(t\).

For analytic generators, the only obstruction to
\(\mathsf{Occ}_1(\phi;b,\lambda)\) is the vanishing of all bilateral increments.

\begin{keytheorem}\label{occ:dichotomy}
Let \(b>1\), \(b^{-1}<\lambda<1\), and let
\(\phi\colon\mathbb R\to\mathbb R\) be real analytic of period one.
Then exactly one of the following holds.
\begin{enumerate}[label=\textup{(\roman*)},leftmargin=*]
\item \(\Delta_z^\phi\equiv0\) for every \(z\in K_b\).
\item \(\mathsf{Occ}_1(\phi;b,\lambda)\) holds.
\end{enumerate}
\end{keytheorem}

\begin{proof}[Proof of the Main Theorem assuming Theorems~\ref{phys:main} and~\ref{occ:dichotomy}]
If \(W\) is real analytic, it is globally Lipschitz by
Theorem~\ref{thm:realregularity}. The graph map \(x\mapsto(x,W(x))\)
is then bi-Lipschitz onto its image. Thus \(\dim_H\Gamma_I=1\), and
for bounded \(I\) the image \(\nu_I\) of normalized Lebesgue measure
is exact dimensional of dimension one.

Otherwise \(\Delta_0^\phi=B_\phi\not\equiv0\) by
Lemma~\ref{lem:rigid-orbit}. Theorem~\ref{occ:dichotomy} gives
\(\mathsf{Occ}_1(\phi;b,\lambda)\), so Theorem~\ref{phys:main} gives
both dimension assertions. The finiteness assertion was proved at the
end of \S\ref{sec:fourier-criterion}.
\end{proof}

\emph{Recentering and rescaling.}
We record two properties of \(\Delta_z^\phi\) used in both proofs.
The shift \((\mathcal S z)_j=z_{j+1}\) satisfies
\(\mathcal S\mathbf q_b(x)=\mathbf q_b(bx)\), so it acts on \(K_b\)
by a group automorphism and preserves \(m_b\). Reindexing gives
\begin{equation}\label{phys:recenter-all}
 \Delta_z(x+b^{-n}u)-\Delta_z(x)
 =\lambda^n\Delta_{\mathcal S^n(z+\mathbf q_b(x))}(u)
 \qquad(n\in\mathbb Z).
\end{equation}
Thus centring at any fixed \(x\) and rescaling preserves the law of the
increment when \(z\) has distribution \(m_b\).

For \(T,r>0\) and measurable
\(G\colon[-T,T]\to\mathbb R\), write
\[
\mathcal O_T(G,r)=|\{u\in[-T,T]:|G(u)|\le r\}|.
\]
Then \(\mathsf{Occ}_s(\phi;b,\lambda)\) is equivalent to
\[
 \lim_{r\downarrow0}m_b\{z:\mathcal O_T(\Delta_z,Ar)>r^h\}=0
 \qquad(T,A>0,\ 0<h<s).
\]
Indeed, choose \(N\in\mathbb N_0\) with \(T\le b^N\). Substituting
\(u=b^Nv\) and using \eqref{phys:recenter-all} at \(x=0\) gives
\[
 \mathcal O_T(\Delta_z,Ar)\le
 2b^N\mu_{\mathcal S^{-N}z}^\phi([-A\lambda^Nr,A\lambda^Nr]).
\]
For \(h<h'<s\), we have \(2b^N(A\lambda^Nr)^{h'}\le r^h\) for all
sufficiently small \(r\). The desired limit follows from
\(\mathsf{Occ}_s(\phi;b,\lambda)\) and the invariance of \(m_b\) under
\(\mathcal S^{-N}\). The converse follows by taking \(T=A=1\).

\subsection{From occupation estimates to local dimension}\label{phys:local-dimension}

We first establish equidistribution of the phases.
Each character of $\mathbb T^{\mathbb Z}$ is of the form
$\chi_P(z)=\mathbf e(\sum_j n_jz_j)$ for a Laurent polynomial
$P(X)=\sum_j n_jX^j\in\mathbb Z[X,X^{-1}]$. By the density of $\mathbf q_b(\mathbb R)$
in $K_b$,
\begin{equation}\label{phase:character}
 \chi_P(\mathbf q_b(t))=\mathbf e(tP(b)),\qquad
 \chi_P|_{K_b}=1\ \Longleftrightarrow\ P(b)=0.
\end{equation}
By Kronecker's theorem, $K_b$ is the common kernel in $\mathbb T^{\mathbb Z}$
of the characters $\chi_P$ with $P(b)=0$.

\begin{lemma}\label{phys:orbit-average}
Fix $\tau>1$. For Lebesgue-almost every $x\in\mathbb R$, the sequence
$(\mathbf q_b(\tau^j x))_{j\ge0}$ is equidistributed in $K_b$ with respect to $m_b$.
\end{lemma}

\begin{proof}
For \(P(b)\ne0\), the sequence \((\tau^j xP(b))_{j\ge0}\) is
equidistributed modulo one for almost every \(x\)
by \cite[Corollary~1.9]{bugeaud2012}. Since there are only countably
many \(P\), \eqref{phase:character} gives, for almost every \(x\)
and every \(P\),
\[
 \lim_{N\to\infty}\frac1N\sum_{j=0}^{N-1}
 \chi_P(\mathbf q_b(\tau^j x))
 =\mathbf1_{\{P(b)=0\}}=\int_{K_b}\chi_P\,dm_b.
\]
The restricted characters separate points of \(K_b\), so the conclusion
follows from the Stone--Weierstrass theorem.
\end{proof}

By \cite[Proposition~2.9]{kaplan1984}, \(W\) is
\(\alpha\)-H\"older continuous. Since \(\lambda=b^{-\alpha}\),
\eqref{eq:origin-limit} gives the same H\"older bound for \(B_\phi\).

The following estimate involves occupation times at a fixed radius
along a single phase orbit.

\begin{lemma}\label{phys:occupation-product}
Let \(M,n\in\mathbb N\) with \(b^M\ge2\), and put \(r_n=\lambda^{Mn}\).
Suppose that \(E\subset\mathbb R\) is measurable with \(|E|>0\) and
that the graph of \(B_\phi\) over \(E\) lies in an axis-parallel square
of side \(r_n\).

Then there exists \(x\in E\) such that
\[
 \frac{|E|}{r_n}\le
 \prod_{i=\lceil\alpha n\rceil}^{n-1}\min\left\{1,\,
 4\mu_{\mathbf q_b(b^{Mi}x)}^\phi([-A\lambda^M,A\lambda^M])\right\},
\]
where \(A=1+C_B\) and \(C_B\) is an \(\alpha\)-H\"older constant for \(B_\phi\).
\end{lemma}

\begin{proof}
Put \(L=\lceil\alpha n\rceil\) and let \(H_{L-1}\) be the horizontal
projection of the square. Write \(d(H)=|E\cap H|/|H|\).
For \(i=L,\ldots,n\), divide \(H_{i-1}\) into
\(\lceil b^{Mi}|H_{i-1}|\rceil\) equal subintervals and let \(H_i\)
be one on which \(E\) has maximal density. Since \(|H_{L-1}|=r_n\ge b^{-ML}\)
and \(b^M\ge2\), induction gives
\[
 \tfrac12 b^{-Mi}<|H_i|\le b^{-Mi}.
\]
By maximality, \(0<d(H_{L-1})\le d(H_L)\le\cdots\le d(H_n)\).

Since \(d(H_n)>0\), we may fix
\[
 x\in E\cap H_n.
\]
By construction, \(x\in H_i\) for every \(L\le i\le n\).

For \(L\le i<n\), let \(U_i\) be the union of the children of \(H_i\)
that meet \(E\). By the choice of \(H_{i+1}\),
\[
 d(H_i)\le\frac{|U_i|}{|H_i|}\,d(H_{i+1}).
\]
To estimate \(|U_i|\), fix \(y\in U_i\) and choose \(x'\in E\) in
the same child as \(y\). 
Hence
\[
 \begin{aligned}
 |B_\phi(y)-B_\phi(x)|
 &\le |B_\phi(y)-B_\phi(x')|+|B_\phi(x')-B_\phi(x)|\\
 &\le C_B\lambda^{M(i+1)}+r_n
 \le A\lambda^{M(i+1)}.
 \end{aligned}
\]

Put \(u=b^{Mi}(y-x)\). Then \(|u|\le1\) and, by
\eqref{phys:recenter-all} with \(z=0\),
\[
 |\Delta_{\mathbf q_b(b^{Mi}x)}^\phi(u)|
 =\lambda^{-Mi}|B_\phi(y)-B_\phi(x)|\le A\lambda^M.
\]
Thus
\[
 b^{Mi}(U_i-x)\subseteq
 \bigl\{u\in[-1,1]:
 |\Delta_{\mathbf q_b(b^{Mi}x)}^\phi(u)|\le A\lambda^M\bigr\}.
\]
Taking lengths and recalling that \(\mu_z^\phi\) is the image of
normalized Lebesgue measure on \([-1,1]\), we obtain
\[
 b^{Mi}|U_i|\le
 2\mu_{\mathbf q_b(b^{Mi}x)}^\phi([-A\lambda^M,A\lambda^M]).
\]
Dividing by \(b^{Mi}|H_i|>\tfrac12\) and using \(U_i\subset H_i\) gives
\[
 \frac{d(H_i)}{d(H_{i+1})}\le\frac{|U_i|}{|H_i|}\le
 \min\left\{1,\,4\mu_{\mathbf q_b(b^{Mi}x)}^\phi
 ([-A\lambda^M,A\lambda^M])\right\}.
\]
Multiplying over \(L\le i<n\) gives the claim, since
\(|E|/r_n=d(H_{L-1})\le d(H_L)\) and \(d(H_n)\le1\).
\end{proof}

\begin{proof}[Proof of Theorem~\ref{phys:main}]
Let \(I\) be a bounded interval of positive length. Fix \(0<h<t<t'<s\).
With \(A\) as in Lemma~\ref{phys:occupation-product}, put
\[
 G_M=\{z\in K_b:4\mu_z^\phi([-A\lambda^M,A\lambda^M])<\lambda^{Mt}\}.
\]
By continuity of \(z\mapsto\Delta_z^\phi(u)\) and the reverse Fatou lemma,
\(z\mapsto\mu_z^\phi([-r,r])\) is upper semicontinuous. Thus \(G_M\) is open.
Since \(4(A\lambda^M)^{t'}<\lambda^{Mt}\) for all large \(M\), the
assumption \(\mathsf{Occ}_s(\phi;b,\lambda)\) gives
\[
 m_b(K_b\setminus G_M)
 \le m_b\{z:\mu_z^\phi([-A\lambda^M,A\lambda^M])>(A\lambda^M)^{t'}\}
 \longrightarrow0.
\]
Fix \(M\) with \(b^M\ge2\) and \(m_b(G_M)>h/t\).

By Lemma~\ref{phys:orbit-average} with \(\tau=b^M\), for Lebesgue-almost
every \(x\),
\[
 \eta_n^x:=\frac1n\sum_{i=0}^{n-1}\delta_{\mathbf q_b(b^{Mi}x)}
 \xrightarrow{\mathrm w}m_b.
\]
Put \(L=\lceil\alpha n\rceil\). Since \(L/n\to\alpha<1\),
\[
 \frac1{n-L}\sum_{i=L}^{n-1}\delta_{\mathbf q_b(b^{Mi}x)}
 =\frac{\eta_n^x-(L/n)\eta_L^x}{1-L/n}
 \xrightarrow{\mathrm w}m_b.
\]
Write \(k_n(x)=\#\{L\le i<n:\mathbf q_b(b^{Mi}x)\in G_M\}\).
By the Portmanteau theorem for open sets,
\[
 \liminf_{n\to\infty}\frac{k_n(x)}{n-L}\ge m_b(G_M)>\frac ht.
\]
Hence the sets
\[
 E_N=\bigcap_{n\ge N}\{x\in I:t k_n(x)\ge h(n-L)\}
\]
increase to a set of full measure in \(I\). Let \(\widetilde\nu_N\) be
the restriction of \(\widetilde\nu_I\) to the graph of \(B_\phi\) over \(E_N\).

For \(n\ge N\) and an axis-parallel square \(Q\) of side
\(r_n=\lambda^{Mn}\), put \(E=\{x\in E_N:(x,B_\phi(x))\in Q\}\).
If \(|E|>0\), Lemma~\ref{phys:occupation-product} gives a point
\(x\in E\subset E_N\) such that
\[
 \begin{aligned}
 |I|\,\widetilde\nu_N(Q)=|E|
 &\le r_n\prod_{i=L}^{n-1}\min\left\{1,\,
 4\mu_{\mathbf q_b(b^{Mi}x)}^\phi([-A\lambda^M,A\lambda^M])\right\}\\
 &\le r_n(\lambda^{Mt})^{k_n(x)}
 \le r_n\lambda^{Mh(n-L)}
 \ll_M r_n^{1+(1-\alpha)h}.
 \end{aligned}
\]

By the differentiation theorem for measures,
\[
 \lim_{r\downarrow0}\frac{\widetilde\nu_N(B(z,r))}{\widetilde\nu_I(B(z,r))}
 =1\qquad\text{for \(\widetilde\nu_N\)-almost every \(z\).}
\]
For such \(z\), choose \(n\) with \(r_{n+1}<2r\le r_n\). As \(r\downarrow0\),
\[
 \begin{aligned}
 \widetilde\nu_I(B(z,r))
 &=(1+o(1))\,\widetilde\nu_N(B(z,r))\\
 &\le (1+o(1))\,\widetilde\nu_N\bigl(z+[-r_n/2,r_n/2]^2\bigr)\\
 &\ll_{I,M} r_n^{1+(1-\alpha)h}
 \ll_{I,M} r^{1+(1-\alpha)h}.
 \end{aligned}
\]
Since \(\widetilde\nu_N\uparrow\widetilde\nu_I\), we obtain
\[
 \underline{\dim}_{\mathrm{loc}}\widetilde\nu_I(z)
 \ge 1+(1-\alpha)h
 \qquad\text{for \(\widetilde\nu_I\)-almost every \(z\).}
\]
Let \(h\uparrow s\) along a sequence and use the bi-Lipschitz
equivalence in \S\ref{phys:magnifications} to obtain the lower bound for
\(\nu_I\).

Suppose now that \(s=1\). Since \(W\) is \(\alpha\)-H\"older continuous,
\(\overline{\dim}_{\mathrm B}\Gamma_I\le 2-\alpha=D\).
Hence, by \cite[Theorem~1.9.5(ii)]{baranysimonsolomyak2023},
for \(\nu_I\)-almost every \(z\),
\[
 D\le\underline{\dim}_{\mathrm{loc}}\nu_I(z)
 \le\overline{\dim}_{\mathrm{loc}}\nu_I(z)
 \le\overline{\dim}_{\mathrm B}\Gamma_I\le D.
\]
Thus \(\nu_I\) is exact dimensional of dimension \(D\), and the mass
distribution principle gives
\[
 D\le\dim_H\Gamma_I\le\overline{\dim}_{\mathrm B}\Gamma_I\le D.
\]
For unbounded \(I\), choose \(n_0\) with \(|I\cap[-n_0,n_0]|>0\).
By countable stability,
\[
 \dim_H\Gamma_I=\sup_{n\ge n_0}\dim_H\Gamma_{I\cap[-n,n]}=D.
 \qedhere
\]
\end{proof}

\subsection{Conditioning and the arithmetic of the phase group}\label{phys:arithmetic}

Let \(Z\colon(\Omega,\mathcal F,\mathbb P)\to K_b\) have law \(m_b\).
For any sub-\(\sigma\)-algebra \(\mathcal H\subseteq\mathcal F\),
\[
 \begin{aligned}
 m_b\{z:\mu_z^\phi([-r,r])>r^h\}
 =\mathbb E\left[
 \mathbb P\{\mu_Z^\phi([-r,r])>r^h
 \mid\mathcal H\}\right].
 \end{aligned}
\]
To establish \(\mathsf{Occ}_1(\phi;b,\lambda)\), it therefore suffices
to estimate the average of these conditional probabilities.
Although \(\Delta_Z^\phi\) may be nowhere differentiable, the sum
over \(j<0\) in the series
\[
 \Delta_Z^\phi(u)=\sum_{j\in\mathbb Z}\lambda^j
 \bigl[\phi(Z_j+b^ju)-\phi(Z_j)\bigr]
\]
is smooth in \(u\) when \(\phi\) is real analytic.
Hence, for \(z,z'\in K_b\),
\[
z_j=z_j'\quad(j\ge0)
\quad\Longrightarrow\quad
\Delta_z^\phi-\Delta_{z'}^\phi\in C^\infty(\mathbb R).
\]
This suggests conditioning on the nonnegative
coordinates of \(Z\), that is, taking \(\mathcal H=\sigma(Z_j:j\ge0)\). How much randomness remains in \((Z_j)_{j<0}\) depends on the arithmetic of \(b\).

If \(b\) is transcendental, \eqref{phase:character} gives
\(K_b=\mathbb T^{\mathbb Z}\) with product Haar measure.
In Section~\ref{tr:section} we condition on
\(\mathcal H=\sigma(Z_k:k\ne j)\) for a fixed \(j<0\), leaving
\(Z_j\) uniformly distributed on \(\mathbb T\).

Suppose now that \(b\) is algebraic, with primitive irreducible polynomial
\(P_b(X)=p+a_1X+\cdots+a_dX^d\), \(p>0\).
By \eqref{phase:character} and Gauss's lemma,
\begin{equation}\label{phase:recurrence}
 z\in K_b\quad\Longleftrightarrow\quad
 pz_k+\sum_{j=1}^d a_jz_{k+j}=0\quad\text{in }\mathbb T
 \quad(k\in\mathbb Z).
\end{equation}
See also Lind and Schmidt~\cite[Example~2.1]{lindschmidt2019}.
Since \(\gcd(p,a_1,\ldots,a_d)=1\), these relations determine each
coordinate from all the others.

If the roots \(\beta_1=b,\ldots,\beta_d\) of \(P_b\) all have modulus
at least one, then
\[
 p=|a_d|\,b\prod_{j=2}^d|\beta_j|\ge b>1.
\]
In Section~\ref{jet:section} we condition on
\[
\mathcal H_m=\sigma(Z_j:j\ge-m),\qquad m\in\mathbb N_0.
\]
Given \(\mathcal H_m\), the recurrence \eqref{phase:recurrence} allows exactly \(p\) possible values for \(Z_{-m-1}\), each with conditional probability \(1/p\) by Haar invariance. This holds at each successive step into the past (see \S\ref{pred:past}).
The contribution of these remaining random coordinates to \(\Delta_Z^\phi(u)\) is
\[
R_m(u)=\sum_{k>m}\lambda^{-k}
[\phi(Z_{-k}+b^{-k}u)-\phi(Z_{-k})].
\]
By Taylor's theorem, uniformly for \(|u|\le1\),
\[
 R_m(u)=uR_m'(0)+O((b^2\lambda)^{-m}u^2),\qquad
 R_m'(0)=\sum_{k>m}(b\lambda)^{-k}\phi'(Z_{-k}).
\]
We are thus led to study the conditional distribution of \(R_m'(0)\)
given \(\mathcal H_m\).

When \(p=1\), the future \((Z_j)_{j\ge0}\) determines the entire past
\((Z_j)_{j<0}\), so \(\mathcal H_m=\sigma(Z)\). In this case \(b\)
must have a conjugate \(\beta_-\) with \(|\beta_-|<1\), which allows
us to vary the phase so that the changes in \(z_j\) decay exponentially
as \(j\to\infty\). Indeed, since \(P_b(\beta_-)=0\),
\eqref{phase:recurrence} gives
\[
 U(t)=\bigl(t\operatorname{Re}(w\beta_-^j)\bmod1\bigr)_{j\in\mathbb Z}
 \in K_b\qquad(t\in\mathbb R).
\]
Here \(w\) is a unit complex number chosen so that
\(\operatorname{Re}(w\beta_-^j)\ne0\) for every \(j\).
Let \(Y\sim m_b\) and \(T\sim\operatorname{Unif}[0,1]\) be independent.
Haar invariance gives
\[
 Y+U(T)\sim m_b.
\]
Thus in Section~\ref{conj:section} we may take \(Z=Y+U(T)\).
Conditioning on \(\mathcal H=\sigma(Y)\) leaves \(T\) as the only
random parameter in \(u\mapsto\Delta_{Y+U(T)}^\phi(u)\).

\begin{proof}[Proof of Theorem~\ref{occ:dichotomy}]
By Lemma~\ref{lem:rigid-orbit} and \S\ref{phys:magnifications}, for
every real analytic function \(g\) of period one,
\[
 W^g\text{ is real analytic}
 \quad\Longleftrightarrow\quad B_g\equiv0
 \quad\Longleftrightarrow\quad
 \Delta_z^g\equiv0\ \text{for all }z\in K_b.
\]
If \textup{(i)} holds, then \(\mu_z^\phi=\delta_0\) for every \(z\in K_b\),
so \textup{(ii)} fails.

Suppose that \textup{(i)} fails. Then \(\phi\) is nonconstant.
If \(b\) is transcendental or has a conjugate of modulus less than one,
\textup{(ii)} follows from Theorem~\ref{tr:anchor}
or Theorem~\ref{conj:physical}, respectively.

In the remaining case, let \(m,f,H\) be as in
Proposition~\ref{prop:normalform}. Since \(W^{\phi-f(m\,\cdot)}=H\)
is real analytic, we have \(\Delta_z^{\phi-f(m\,\cdot)}\equiv0\)
for every \(z\in K_b\). Hence
\[
 \Delta_Z^\phi
 =\Delta_{mZ}^f(m\,\cdot)
 \overset{\rm law}=
 \Delta_Z^f(m\,\cdot),
\]
where the last equality follows from \(mK_b=K_b\) and Haar invariance.
Thus \textup{(ii)} follows from Theorem~\ref{pred:physical} and
\S\ref{phys:occupation}.
\end{proof}

\section{Transcendental bases}\label{tr:section}

For transcendental \(b\), we obtain a quantitative form of
\(\mathsf{Occ}_1(\phi;b,\lambda)\) for every nonconstant \(C^2\)
generator \(\phi\).

\begin{theorem}\label{tr:anchor}
Let $b>1$ be transcendental, let $b^{-1}<\lambda<1$, and let $\phi$ be
a nonconstant real-valued $C^2$ function of period one.
For every $0<h<1$ there are constants $C,\delta>0$, depending only
on $b,\lambda,\phi,h$, such that
\[
 m_b\{z:\mu_z^\phi([-r,r])>r^h\}\le Cr^\delta\qquad(0<r<1).
\]
In particular, $\mathsf{Occ}_1(\phi;b,\lambda)$ holds.
\end{theorem}

\begin{proof}
Since \(\phi''\not\equiv0\), there exist a closed arc \(J\subset\mathbb T\)
of positive length, \(c>0\) and \(k_0\ge1\) such that, whenever
\(k\ge k_0\) and \(z_{-k}\in J\),
\[
 \begin{aligned}
 \bigl|\partial_{z_{-k}}\Delta_z^\phi(u)\bigr|
 &=(b\lambda)^{-k}|u|
 \left|\int_0^1\phi''(z_{-k}+tb^{-k}u)\,dt\right|\\
 &\ge c(b\lambda)^{-k}|u|
 \end{aligned}
\]
for all \(u\in[-1,1]\).

Put \(E_k=\{z\in K_b:z_{-k}\in J\}\). Since \(b\) is transcendental,
\(m_b\) is product Haar measure. Conditioning on all coordinates except
\(z_{-k}\) and changing variables on \(J\), we obtain
\[
 m_b\{z\in E_k:|\Delta_z^\phi(u)|\le r\}
 \ll\min\left\{1,\frac{(b\lambda)^kr}{|u|}\right\}
 \qquad(k\ge k_0,\ 0<|u|\le1).
\]

Fix \(0<h<1\) and \(0<r<1\), and put
\(A_r=\{z\in K_b:\mu_z^\phi([-r,r])>r^h\}\).
By Markov's inequality and Fubini's theorem,
\[
 \begin{aligned}
 m_b(A_r\cap E_k)
 &\ll r^{-h}\int_0^1\min\left\{1,\frac{(b\lambda)^kr}{u}\right\}\,du\\
 &\ll (b\lambda)^k r^{1-h}\log(e/r).
 \end{aligned}
\]
By independence, for every \(N\ge1\),
\[
 m_b\!\left(\bigcap_{k=k_0}^{k_0+N-1}E_k^c\right)=(1-|J|)^N.
\]
Hence
\[
 \begin{aligned}
 m_b(A_r)
 &\le (1-|J|)^N+\sum_{k=k_0}^{k_0+N-1}m_b(A_r\cap E_k)\\
 &\ll (1-|J|)^N+(b\lambda)^N r^{1-h}\log(e/r).
 \end{aligned}
\]
Taking
\[
 N=\left\lceil\varepsilon\log(1/r)\right\rceil,\qquad
 0<\varepsilon<\frac{1-h}{\log(b\lambda)},
\]
we obtain \(m_b(A_r)=O(r^\delta)\) for some \(\delta>0\).
\end{proof}

\section{Conditional slope measures for algebraic bases}\label{jet:section}

Throughout this section, let \(b>1\) be algebraic with
primitive irreducible polynomial \(P_b(X)=p+a_1X+\cdots+a_dX^d\),
where \(p\ge2\). Fix \(b^{-1}<\lambda<1\) and let
$f\colon\mathbb R\to\mathbb R$ be nonconstant, real analytic and of period one,
with normalized Fourier support. Put
\[
 \alpha=-\frac{\log\lambda}{\log b},\qquad
 \gamma=(b\lambda)^{-1},\qquad
 s_{b,\lambda}=\min\left\{1,\frac{\log p}{\log(b\lambda)}\right\}.
\]

\begin{theorem}\label{pred:anchor}\label{pred:physical}
For \(0<h<\min\{1,s_{b,\lambda}/\alpha\}\) there are \(C,\xi>0\) such that
\[
 m_b\{z:\mu_z^f([-r,r])>r^h\}\le Cr^\xi\qquad(0<r<1).
\]
In particular, \(\mathsf{Occ}_1(f;b,\lambda)\) holds whenever
\(s_{b,\lambda}\ge\alpha\), or equivalently \mbox{\(p\ge b^{\alpha(1-\alpha)}\)}.
\end{theorem}

We first use directional derivatives to separate
distinct pasts and a transversality argument to obtain a small-ball
estimate for the conditional slope measures
(Proposition~\ref{jet:scalar}).
In \S\ref{pred:occupation}, we deduce Theorem~\ref{pred:anchor}
from this estimate by using the slope of the tail as a projection
parameter.

\subsection[Conditional slope measures]{Conditional slope measures}\label{pred:past}

Let $\Lambda=\{0,\ldots,p-1\}$ and $a=(a_1,\ldots,a_d)$. For
$i\in\Lambda$ and $x=(x_0,\ldots,x_{d-1})\in\mathbb R^d$, put
\[
 R_ix=\left(\frac{i-a\cdot x}{p},x_0,\ldots,x_{d-2}\right).
\]
If $x$ is a lift of $(z_0,\ldots,z_{d-1})$, the possible values of
$(z_{-1},z_0,\ldots,z_{d-2})$ are $R_ix\bmod\mathbb Z^d$, $i\in\Lambda$.
Indeed, the first coordinates modulo one are the $p$ solutions of
$pz_{-1}=-a\cdot x$ in $\mathbb T$ \cite[Section~5]{kitchensschmidt1989}.

Let $\Lambda^*=\bigcup_{n\ge0}\Lambda^n$ and $\Sigma=\Lambda^{\mathbb N}$.
Equip $\Sigma$ with the uniform product measure $\mathbb P$ and denote
the left shift by $\tau$. For a word $\mathbf u=u_1\cdots u_n\in\Lambda^n$,
write $|\mathbf u|=n$ and $R_{\mathbf u}=R_{u_n}\circ\cdots\circ R_{u_1}$,
with $R_{\varnothing}$ the identity for the empty word.
Set $|\mathbf i|=\infty$ for $\mathbf i\in\Sigma$.
For $\mathbf i\in\Lambda^*\cup\Sigma$ write $\mathbf i|_n$ for its prefix
of length $n$ and define $x_{-n}=x_{-n}(x,\mathbf i)$ by
\[
 R_{\mathbf i|_n}x=(x_{-n},\ldots,x_{d-1-n})
 \qquad(1\le n\le|\mathbf i|).
\]

Let $m_{\mathbb T^d}$ denote the Haar probability measure on $\mathbb T^d$,
identified with Lebesgue measure on $[0,1)^d$.
The following lemma describes the conditional law
of the past given the future and the stationarity of the coding.

\begin{lemma}\label{pred:stationarity}
Let $Z\sim m_b$ and $X_0=(Z_0,\ldots,Z_{d-1})$.
\begin{enumerate}[label=\textup{(\roman*)}]
\item $X_0\sim m_{\mathbb T^d}$.

\item Given $(Z_j)_{j\ge0}$, the past $(Z_{-n})_{n\ge1}$
has the law of $(x_{-n}(x,\mathbf i)\bmod1)_{n\ge1}$
under $\mathbb P$, for any lift $x$ of $X_0$.

\item If $(x,\mathbf i)\sim m_{\mathbb T^d}\otimes\mathbb P$, then
\[
 (R_{\mathbf i|_n}x\bmod\mathbb Z^d,\tau^n\mathbf i)
 \sim m_{\mathbb T^d}\otimes\mathbb P
 \qquad(n\ge0).
\]

\item For every $x\in\mathbb R^d$ and $k\in\mathbb Z^d$,
each $\mathbf i\in\Sigma$ admits a unique $\mathbf i'\in\Sigma$ such that
\[
 R_{\mathbf i'|_n}(x+k)-R_{\mathbf i|_n}x\in\mathbb Z^d
 \qquad(n\ge0).
\]
The bijection $\mathbf i\mapsto\mathbf i'$ preserves $\mathbb P$
and permutes the cylinders of each length.
\end{enumerate}
\end{lemma}

The proof of Lemma~\ref{pred:stationarity} is given in
Appendix~\ref{app:past}.

For a past coded by \(\mathbf i\in\Sigma\), the derivative at the
origin of the sum over the negative indices is
\[
 \left.\frac{d}{du}\right|_{u=0}
 \sum_{n\ge1}\lambda^{-n}
 [f(x_{-n}+b^{-n}u)-f(x_{-n})]
 =\sum_{n\ge1}\gamma^n f'(x_{-n}).
\]
For $x\in\mathbb R^d$ and $\mathbf i\in\Lambda^*\cup\Sigma$, define
the normalized slope
\[
 S(x,\mathbf i)=\sum_{n=1}^{|\mathbf i|}\gamma^{n-1}f'(x_{-n}).
\]
By Lemma~\ref{pred:stationarity}\textup{(ii)}, given the
future, the normalized slope has distribution
\[
 \nu_x=(S(x,\cdot))_*\mathbb P,\qquad x\bmod\mathbb Z^d=X_0.
\]

\begin{remark}
Uniform convergence gives continuity of $S$ on $\mathbb R^d\times\Sigma$.
Thus $x\mapsto\nu_x(B)$ is Borel measurable for every Borel set
$B\subset\mathbb R$. By Lemma~\ref{pred:stationarity}\textup{(iv)},
$\nu_{x+k}=\nu_x$ for $k\in\mathbb Z^d$.

For integer $b$, we have $p=b$ and $R_ix=(x+i)/b$. Thus $S$ is the
series in Shen~\cite[(1.1)--(1.2)]{shen2018} with $\psi=f'$, and $\nu_x$
is the fibre measure $m_x$ in Ren~\cite[\S1.1]{ren2024srb} with $\phi=f'$.
\end{remark}

The following proposition gives an averaged
small-ball estimate for the conditional slope measures.
Write \(I_r(y)=[y-r,y+r]\).

\begin{proposition}\label{jet:scalar}
For every $A>0$ and $0<h<s_{b,\lambda}$ there exist $C,\eta>0$ such that
\begin{equation}\label{jet:scalar-bound}
 \int_{\mathbb T^d}
 \nu_x\{y:\nu_x(I_{Ar}(y))>r^h\}\,dm_{\mathbb T^d}(x)
 \le Cr^\eta\qquad(0<r<1).
\end{equation}
\end{proposition}

\subsection{Separation by directional derivatives}\label{jet:separation}

To separate distinct pasts, we consider \(S\)
and its derivatives along the direction
\(v_b=(1,b,\ldots,b^{d-1})\).
Write $\partial_{v_b}$ for differentiation along $v_b$.
Since $P_b(b)=0$, we have
$R_i(x+tv_b)=R_ix+b^{-1}tv_b$, and hence
\[
 x_{-n}(x+tv_b,\mathbf i)
 =x_{-n}(x,\mathbf i)+b^{-n}t\qquad(1\le n\le|\mathbf i|).
\]
For $j\ge0$, put $\gamma_j=\gamma b^{-j}$.
For $\mathbf i\in\Lambda^*\cup\Sigma$, define the normalized
directional derivatives by
\begin{equation}\label{jet:der}
 S^j(x,\mathbf i):=b^j\partial_{v_b}^{\,j}S(x,\mathbf i)
 =\sum_{n=1}^{|\mathbf i|}\gamma_j^{n-1}f^{(j+1)}(x_{-n}).
\end{equation}
In particular, $S^0=S$ and $\partial_{v_b}S^j=b^{-1}S^{j+1}$.
\begin{subequations}
For $\mathbf u\in\Lambda^*$ and $\mathbf i\in\Lambda^*\cup\Sigma$ we have
\begin{equation}\label{jet:split}
 S^j(x,\mathbf u\mathbf i)
 =S^j(x,\mathbf u)+\gamma_j^{|\mathbf u|}S^j(R_{\mathbf u}x,\mathbf i).
\end{equation}
Thus, for $\mathbf i\in\Sigma$ and $n\ge0$,
\begin{equation}\label{jet:tail}
 |S^j(x,\mathbf i)-S^j(x,\mathbf i|_n)|\le T_j\gamma_j^n,
 \qquad T_j=\frac{\|f^{(j+1)}\|_\infty}{1-\gamma_j}.
\end{equation}
\end{subequations}

For \(\mathbf i,\mathbf i'\in\Sigma\) and \(j\ge0\), write
\[
 \Delta S^j(x)=S^j(x,\mathbf i)-S^j(x,\mathbf i'),\qquad
 \Delta S=\Delta S^0.
\]
If \(\mathbf i\ne\mathbf i'\), let \(\mathbf i\wedge\mathbf i'\) denote
their longest common prefix.
For the integer-base case of the following lemma, see
Ren~\cite[(4.2)--(4.3) and Lemma~4.2]{ren2024srb}.

\begin{lemma}\label{jet:finite}
There exist $M\in\mathbb N_0$ and $\epsilon>0$, depending only on
$b,\lambda,f$, such that for every $x\in\mathbb R^d$ and
all distinct $\mathbf i,\mathbf i'\in\Sigma$,
\[
\max_{0\le j\le M}
 \frac{|\Delta S^j(x)|}
 {\gamma_j^{|\mathbf i\wedge\mathbf i'|}}\ge\epsilon.
\]
\end{lemma}

\begin{proof}
Suppose first that $i_1\ne i'_1$ and fix $x\in\mathbb R^d$.
We have \(\Delta S^j=b^j\partial_{v_b}^{\,j}(\Delta S)\). To prove that
$\Delta S^j(x)\ne0$ for some $j$, it suffices to show that $t\mapsto \Delta S(x+tv_b)$
is real analytic and does not vanish identically.

Write $x'_{-n}=x_{-n}(x,\mathbf i')$. Since
$x_{-n}(x+tv_b,\mathbf i)=x_{-n}+b^{-n}t$, expanding $f'$ in its
Fourier series gives
\[
 \Delta S(x+tv_b)=2\pi i\sum_{n\ge1}\sum_{h\in\mathcal A(f)}
 \gamma^{n-1}h\widehat f(h)
 \bigl(\mathbf e(hx_{-n})-\mathbf e(hx'_{-n})\bigr)
 \mathbf e(hb^{-n}t).
\]
The exponential decay of $\widehat f(h)$ and $\gamma<1$
ensure absolute and uniform convergence in a strip about the real axis,
which gives real analyticity.

Since $i_1\ne i'_1$, we have
$x_{-1}-x'_{-1}=(i_1-i'_1)/p\notin\mathbb Z$.
As $\gcd\mathcal A(f)=1$, we may choose $k\in\mathcal A(f)$ such that
$\mathbf e(kx_{-1})\ne\mathbf e(kx'_{-1})$.
If \(hb^{-n}=k/b\) with \(h\in\mathcal A(f)\), then
\(h=b^{n-1}k\), so normalization forces \(n=1\) and \(h=k\).
Integrating term by term, we obtain
\[
 \lim_{T\to\infty}\frac1{2T}\int_{-T}^T
 \Delta S(x+tv_b)\mathbf e(-kt/b)\,dt
 =2\pi i k\widehat f(k)
 \bigl(\mathbf e(kx_{-1})-\mathbf e(kx'_{-1})\bigr)\ne0.
\]
Thus $t\mapsto \Delta S(x+tv_b)$
is not identically zero. It follows that $\Delta S^j(x)\ne0$ for some $j\ge0$.

By uniform convergence in \eqref{jet:der}, each $\Delta S^j$ is
continuous in $(x,\mathbf i,\mathbf i')$. Thus for some $M\in\mathbb N_0$,
\[
 \epsilon:=
 \inf_{\substack{x\in\mathbb R^d\\
                  \mathbf i,\mathbf i'\in\Sigma,\ i_1\ne i'_1}}
 \max_{0\le j\le M}|\Delta S^j(x)|
 =
 \min_{\substack{x\in[0,1]^d\\
                  \mathbf i,\mathbf i'\in\Sigma,\ i_1\ne i'_1}}
 \max_{0\le j\le M}|\Delta S^j(x)|>0.
\]
The equality follows from Lemma~\ref{pred:stationarity}\textup{(iv)}
and the periodicity of $f$, and the strict inequality from compactness.

In general, let $\ell=|\mathbf i\wedge\mathbf i'|$.
Since $i_{\ell+1}\ne i'_{\ell+1}$, the decomposition
\eqref{jet:split} and the preceding estimate give
\[
\begin{aligned}
\max_{0\le j\le M}\frac{|\Delta S^j(x)|}{\gamma_j^\ell}
=\max_{0\le j\le M}
\bigl|S^j(R_{\mathbf i|_\ell}x,\tau^\ell\mathbf i)
-S^j(R_{\mathbf i|_\ell}x,\tau^\ell\mathbf i')\bigr|
\ge\epsilon.
\end{aligned}
\]
\end{proof}

Fix \(M,\epsilon\) as in Lemma~\ref{jet:finite}.
For each integer \(0\le J\le M\), put
\[
 Y_J(x,\mathbf i)=(S^j(x,\mathbf i))_{j=0}^J,\qquad
 \nu_{J,x}=(Y_J(x,\cdot))_*\mathbb P.
\]
In particular, $\nu_{0,x}=\nu_x$.
By Lemma~\ref{pred:stationarity}\textup{(iv)} and the
periodicity of the derivatives of \(f\), \(\nu_{J,x}\) depends only on
\(x\bmod\mathbb Z^d\).
For $A>0$ and each integer $m\ge0$, let
\[
 B_J(m,A)=\prod_{j=0}^J[-A\gamma_j^m,A\gamma_j^m].
\]

\begin{remark}\label{rem:jet-highest}
Lemma~\ref{jet:finite} gives the uniform bound
\begin{equation}\label{jet:highest}
 \sup_{x,y}\nu_{M,x}\bigl(y+B_M(m,A)\bigr)\ll_A p^{-m}.
\end{equation}
Indeed, choose an integer \(q\ge1\) with \(2A\gamma^q<\epsilon\).
If two distinct sequences \(\mathbf i,\mathbf i'\) map into
\(y+B_M(m,A)\) under \(Y_M(x,\cdot)\), then for some \(0\le j\le M\),
\[
 \epsilon\gamma_j^{|\mathbf i\wedge\mathbf i'|}
 \le |\Delta S^j(x)|
 \le 2A\gamma_j^m.
\]
Since \(2A\gamma_j^q<\epsilon\), we have
\(|\mathbf i\wedge\mathbf i'|>m-q\).
Thus the preimage lies in a cylinder of length
\(\max\{0,m-q\}\) and has mass at most \(p^{q-m}\).
\end{remark}

\subsection[Concentration estimates for the slope measures]{Concentration estimates for the slope measures}\label{jet:small-balls}

Let $(x,\mathbf i,\mathbf i')\sim
m_{\mathbb T^d}\otimes\mathbb P\otimes\mathbb P$, with $x$ represented in $[0,1)^d$.
For \(0\le J\le M\), \(m\in\mathbb N\), \(A>0\) and \(\sigma\in\mathbb R\), define
\[
 \begin{aligned}
 P_J(m,A,\sigma)
 &\coloneqq\mathbb P_{x,\mathbf i}
 \{\nu_{J,x}(Y_J(x,\mathbf i)+B_J(m,A))>e^{-\sigma m}\}\\
 &=\int_{\mathbb T^d}\nu_{J,x}
 \{y:\nu_{J,x}(y+B_J(m,A))>e^{-\sigma m}\}\,dm_{\mathbb T^d}(x).
 \end{aligned}
\]
In particular, \(P_J(m,A,\sigma)=0\) for \(\sigma\le0\).
Put
\[
 s_*=s_{b,\lambda}\log(b\lambda)=\min\{\log p,\log(b\lambda)\}.
\]
We prove by downward induction from \(J=M\) to \(J=0\)
that for every \(A>0\) and \(0<\sigma<s_*\) there are \(C,\delta>0\)
such that
\begin{equation}\label{jet:concentration}
 P_J(m,A,\sigma)\le Ce^{-\delta m}\qquad(m\ge1).
\end{equation}

For \(J=0\), \eqref{jet:concentration} gives the estimate in Proposition~\ref{jet:scalar}
at \(r=\gamma^m\) with \(h=\sigma/\log(b\lambda)\).
By \eqref{jet:highest}, \(P_M(m,A,\sigma)=0\) for all sufficiently large
\(m\), since
\(\sigma<s_*\le\log p\). Enlarging \(C\) covers the remaining \(m\).
The following lemma gives the induction step.

\begin{lemma}\label{jet:project}
Fix an integer \(0\le J<M\) and $0<t<s_*$. Suppose
\eqref{jet:concentration} holds at order $J+1$
with exponent $t$ for every $A'>0$. Then \eqref{jet:concentration}
holds at order $J$ for every $A>0$ and every $0<\sigma<t$.
\end{lemma}

To prove Lemma~\ref{jet:project}, we use the following transversality estimate.

\begin{lemma}\label{jet:transverse-prefixes}
For \(0\le J<M\), \(r>0\) and \(0<\rho\le1\),
\[
 \mathbb P_{x,\mathbf i,\mathbf i'}
 \{|\Delta S^J(x)|\le r,\ |\Delta S^{J+1}(x)|>\rho\}
 \ll_J r\rho^{-2}.
\]
\end{lemma}

\begin{proof}
Put \(\varepsilon=b^{-1}\rho\) and
$U(s)=\Delta S^J(x+s v_b)$. By \eqref{jet:der},
\[
 U'(s)=b^{-1}\Delta S^{J+1}(x+s v_b),\qquad
 \|U''\|_\infty\le 2b^{-2}T_{J+2}.
\]
Partition $[0,1]$ into $1+\lfloor2\|U''\|_\infty/\varepsilon\rfloor$ equal intervals.
On each interval meeting $\{|U'|>\varepsilon\}$, $U'$ has constant sign and $|U'|\ge\varepsilon/2$.
By the mean value theorem,
\[
 |\{s\in[0,1]:|U(s)|\le r,\ |U'(s)|>\varepsilon\}|
 \le \frac{4r}{\varepsilon}\left(1+\frac{2\|U''\|_\infty}{\varepsilon}\right)
 \ll_J r\rho^{-2}.
\]
By Lemma~\ref{pred:stationarity}\textup{(iv)}, the law of $(\Delta S^J(x),\Delta S^{J+1}(x))$
under $\mathbb P\otimes\mathbb P$ depends only on
$x\bmod\mathbb Z^d$. For each fixed $s$, the translation $x\mapsto x+sv_b$
preserves $m_{\mathbb T^d}$. Integrating over $0\le s\le1$ gives
\begin{align*}
 &\mathbb P_{x,\mathbf i,\mathbf i'}
 \{|\Delta S^J(x)|\le r,\ |\Delta S^{J+1}(x)|>\rho\}\\
 &\quad=\mathbb E_{x,\mathbf i,\mathbf i'}
 \big|\{s\in[0,1]:|U(s)|\le r,\ |U'(s)|>\varepsilon\}\big|
 \ll_J r\rho^{-2}.\qedhere
\end{align*}
\end{proof}

\begin{proof}[Proof of Lemma~\ref{jet:project}]
Fix \(A>0\) and put \(A'=\max\{1,A\}+2\max_{0\le j\le J+1}T_j\).
By the hypothesis at order \(J+1\), for some \(\delta_A>0\),
\[
 P_{J+1}(n,A',t)\ll_A e^{-\delta_A n}\qquad(n\ge1).
\]
Fix \(0<\sigma<t\). Since \(t<s_*\le\log(1/\gamma_J)\), choose
\(\theta=\theta(J,t)\in(0,1)\) with \(\gamma_J\gamma_{J+1}^{-2\theta}<e^{-t}\).
For large \(m\), put
\[
 \kappa=\frac{\theta}{2}(t-\sigma),\qquad
 n=\lfloor\theta m\rfloor,\qquad Q=B_J(m,A).
\]
We claim that for some \(c_A>0\),
\begin{equation}\label{jet:recursion}
 P_J(m,A,u)\ll_A e^{-c_A m}+P_J(m-n,2A,u-\kappa)
 \qquad(0<u\le\sigma).
\end{equation}

Write \(z=R_{\mathbf i|_n}x\) and put
\begin{align*}
 E_{n,x}&=\{\mathbf i\in\Sigma:
 \nu_{J+1,x}(Y_{J+1}(x,\mathbf i)+B_{J+1}(n,A'))\le e^{-tn}\},\\
 G_x&=\{\mathbf i\in E_{n,x}:
 \nu_{J,z}(Y_J(z,\tau^n\mathbf i)+B_J(m-n,2A))
 \le e^{-(u-\kappa)(m-n)}\},\\
 \eta_x&=(Y_J(x,\cdot))_*(\mathbb P|_{G_x})\le\nu_{J,x}.
\end{align*}
Both membership conditions are Borel in \((x,\mathbf i)\) by continuity
and Fubini's theorem. By \eqref{grid:heavy},
\[
 P_J(m,A,u)\ll_J \mathbb E_x\|\nu_{J,x}-\eta_x\|
       +e^{um}\mathbb E_x\mathcal C_Q(\eta_x).
\]
Since \(\tau^n\mathbf i\) is independent of \(z\) and \(\nu_{J,z}\) is
periodic in \(z\), Lemma~\ref{pred:stationarity}\textup{(iii)} gives
\begin{align*}
 \mathbb E_x\|\nu_{J,x}-\eta_x\|
 &=\mathbb P_{x,\mathbf i}\{\mathbf i\notin G_x\}\\
 &\le P_{J+1}(n,A',t)+P_J(m-n,2A,u-\kappa).
\end{align*}

To estimate the correlation integral, fix \(x\) and \(\mathbf i\in G_x\).
Let
\[
 H=\{\mathbf i'\in G_x:Y_J(x,\mathbf i')\in Y_J(x,\mathbf i)+Q,\
                      |\Delta S^{J+1}(x)|\le\gamma_{J+1}^n\}.
\]
For each cylinder \([\mathbf v]=\mathbf v\Sigma\) of length \(n\) meeting \(H\),
choose \(\mathbf i_0\in H\cap[\mathbf v]\) and put \(z'=R_{\mathbf v}x\).
By \eqref{jet:tail} and \eqref{jet:split}, respectively,
\begin{align*}
 |\Delta S^j(x)|
 &\le A'\gamma_j^n
 &&(\mathbf i'\in[\mathbf v],\ 0\le j\le J+1),\\
 |S^j(z',\tau^n\mathbf i')-S^j(z',\tau^n\mathbf i_0)|
 &\le 2A\gamma_j^{m-n}
 &&(\mathbf i'\in H\cap[\mathbf v],\ 0\le j\le J).
\end{align*}
Since \(\mathbf i\in E_{n,x}\) and \(\mathbf i_0\in G_x\), we obtain
\begin{align*}
 \sum_{\substack{\mathbf v\in\Lambda^n\\{}[\mathbf v]\cap H\ne\varnothing}}p^{-n}
 &\le \nu_{J+1,x}\bigl(Y_{J+1}(x,\mathbf i)+B_{J+1}(n,A')\bigr)
 \le e^{-tn},\\
 p^n\mathbb P(H\cap[\mathbf v])
 &\le \nu_{J,z'}\bigl(Y_J(z',\tau^n\mathbf i_0)+B_J(m-n,2A)\bigr)
 \le e^{-(u-\kappa)(m-n)}.
\end{align*}
Hence \(\mathbb P(H)\le e^{-tn-(u-\kappa)(m-n)}\).
Applying Lemma~\ref{jet:transverse-prefixes} to the remaining pairs
with \(r=A\gamma_J^m\) and \(\rho=\gamma_{J+1}^n\) gives
\begin{align*}
 \mathbb E_x\mathcal C_Q(\eta_x)
 &=\mathbb P_{x,\mathbf i,\mathbf i'}\{\mathbf i,\mathbf i'\in G_x,\
       Y_J(x,\mathbf i')\in Y_J(x,\mathbf i)+Q\}\\
 &\le e^{-tn-(u-\kappa)(m-n)}+C_J A\gamma_J^m\gamma_{J+1}^{-2n}.
\end{align*}
Since \(0<u\le\sigma\) and \(\theta m-1\le n\le\theta m\),
\begin{align*}
 um-tn-(u-\kappa)(m-n)
 &\le -(t-\sigma)n+\kappa m\le t-\sigma-\kappa m,\\
 e^{um}\gamma_J^m\gamma_{J+1}^{-2n}
 &\le e^{-(t-\sigma)m}.
\end{align*}
Hence \(e^{um}\mathbb E_x\mathcal C_Q(\eta_x)\ll_A e^{-\kappa m}\),
which proves \eqref{jet:recursion} with \(c_A=\min\{\theta\delta_A,\kappa\}\).

Put \(K=\lceil\sigma/\kappa\rceil\), \(m_0=m\) and
\(m_{j+1}=m_j-\lfloor\theta m_j\rfloor\).
Since \(m_j\ge(1-\theta)^j m\) and \(\sigma-K\kappa\le0\),
iterating \eqref{jet:recursion} \(K\) times gives
\[
 P_J(m,A,\sigma)\ll_{A,K}\sum_{j=0}^{K-1}e^{-c_{2^jA}m_j}
 \ll_{A,K}e^{-cm},\qquad
 c=\min_{0\le j<K}(1-\theta)^j c_{2^jA}>0.
\]
Enlarging the constant covers bounded \(m\).
\end{proof}

\begin{proof}[Proof of Proposition~\ref{jet:scalar}]
By \eqref{jet:highest} and Lemma~\ref{jet:project},
downward induction gives \eqref{jet:concentration} at \(J=0\)
for every \(A>0\) and \(0<\sigma<s_*\).

Put \(L=\log(b\lambda)\) and choose \(n\ge1\) such that
\(\gamma^n\le r<\gamma^{n-1}\). Since \(hL<s_*\),
\[
 \begin{aligned}
 &\int_{\mathbb T^d}\nu_x\{y:\nu_x(I_{Ar}(y))>r^h\}\,dm_{\mathbb T^d}(x)\\
 &\quad\le P_0(n,A/\gamma,hL)
 \le Ce^{-\delta n}=C(\gamma^n)^{\delta/L}\le Cr^{\delta/L}.
 \end{aligned}
\]
This proves the proposition with \(\eta=\delta/L\).
\end{proof}

Proposition~\ref{jet:scalar} also determines the almost
sure local dimension of the conditional slope measures.
For integer $b$, the following dimension formula is due
to Ren~\cite[Theorems~A and 3.1]{ren2024srb}.

\begin{corollary}\label{cor:slope-dimension}
For $m_{\mathbb T^d}$-almost every $x\in\mathbb T^d$,
the measure $\nu_x$ is exact dimensional with dimension $s_{b,\lambda}$.
\end{corollary}

\begin{proof}
Put \(s=s_{b,\lambda}\). By \eqref{jet:tail} with \(j=0\),
\[
 \operatorname{supp}\nu_x\subseteq [-T_0,T_0]\cap
 \bigcup_{\mathbf u\in\Lambda^n}I_{T_0\gamma^n}\bigl(S(x,\mathbf u)\bigr).
\]
Thus \(\operatorname{supp}\nu_x\) can be covered by
\(O(\min\{p^n,\gamma^{-n}\})=O(\gamma^{-ns})\) intervals of length
\(\gamma^n\). By \cite[Theorem~1.9.5(ii)]{baranysimonsolomyak2023},
for every \(x\),
\[
 \overline{\dim}_{\mathrm{loc}}\nu_x(y)
 \le\overline{\dim}_{\mathrm B}\operatorname{supp}\nu_x\le s
 \qquad\text{for \(\nu_x\)-almost every \(y\).}
\]

For \(0<h<s\), summing \eqref{jet:scalar-bound} with \(A=1\)
over \(r=\gamma^n\) gives
\[
 \sum_{n\ge1}\int_{\mathbb T^d}
 \nu_x\{y:\nu_x(I_{\gamma^n}(y))>\gamma^{nh}\}\,dm_{\mathbb T^d}(x)
 \ll\sum_{n\ge1}\gamma^{n\eta}<\infty.
\]
By Fubini and Borel--Cantelli, for \(m_{\mathbb T^d}\)-almost every \(x\)
and \(\nu_x\)-almost every \(y\), we have
\(\nu_x(I_{\gamma^n}(y))\le\gamma^{nh}\) for all large \(n\). Hence
\[
 \underline{\dim}_{\mathrm{loc}}\nu_x(y)
 =\liminf_{n\to\infty}\frac{\log\nu_x(I_{\gamma^n}(y))}{n\log\gamma}
 \ge h.
\]
Letting \(h\uparrow s\) along a sequence completes the proof.
\end{proof}

\subsection{From conditional slopes to occupation times}\label{pred:occupation}

\begin{proof}[Proof of Theorem~\ref{pred:anchor}]
Let \(Z\sim m_b\) and \(F=\Delta_Z^f\). By \eqref{phys:recenter-all}
and Haar invariance,
\[
 b^{n\alpha}\bigl(F(x+b^{-n}\cdot)-F(x)\bigr)
 \overset{\rm law}=F\qquad(x\in\mathbb R,\ n\in\mathbb N_0).
\]
For \(0<r<1\), choose \(m\in\mathbb N_0\) with
\((\gamma/b)^{m+1}\le r<(\gamma/b)^m\) and put
\(\delta=\gamma^{m+1}\asymp r^{(1-\alpha)/(2-\alpha)}\).
Set
\[
 \begin{aligned}
 \bar F(x)&=\sum_{j\ge-m}\lambda^j
 \bigl(f(Z_j+b^jx)-f(Z_j)\bigr),\\
 \Theta&=\sum_{n\ge1}\gamma^{n-1}f'(Z_{-m-n}).
 \end{aligned}
\]
Taylor's theorem gives
\begin{equation}\label{pred:decomposition}
 \sup_{x\in[-1,2]}|F(x)-\bar F(x)-\delta\Theta x|
 \ll\sum_{k>m}(\gamma/b)^k\ll r.
\end{equation}

The function \(\bar F\) is measurable with respect to
\(\mathcal H_m=\sigma(Z_j:j\ge-m)\), and \(|\Theta|\le T_0\).
By Lemma~\ref{pred:stationarity}\textup{(i)--(ii)} applied to
\(\mathcal S^{-m}Z\),
\[
 X_m=(Z_{-m},\ldots,Z_{d-1-m})\sim m_{\mathbb T^d},\qquad
 \operatorname{Law}(\Theta\mid\mathcal H_m)=\nu_{X_m}.
\]
Thus for \(0<h<s_{b,\lambda}\), Proposition~\ref{jet:scalar} gives
\[
 \mathbb E\bigl[\nu_{X_m}\{y:\nu_{X_m}(I_v(y))>v^h\}\bigr]
 \ll v^\xi
\]
for some \(\xi>0\) independent of \(m\).
For \(0<h<\min\{1,s_{b,\lambda}/\alpha\}\), Proposition~\ref{projection:gain}
with \(H(x)=x\), \(\beta=1\) and \(t=s_{b,\lambda}\) now gives
\[
 m_b\{z:\mu_z^f([-r,r])>r^h\}
 =\Pr\{\mathcal O_1(F,r)>2r^h\}
 \ll r^{\xi'}
\]
for some \(\xi'>0\). Enlarging the constant covers all \(0<r<1\).
\end{proof}

\section[Algebraic bases with a contracting conjugate]{Algebraic bases with a contracting conjugate}\label{conj:section}

\begin{theorem}\label{conj:physical}
Let \(b>1\) be algebraic with a conjugate \(\beta_-\) satisfying
\(0<|\beta_-|<1\), and let \(b^{-1}<\lambda<1\).
Then \(\mathsf{Occ}_1(\phi;b,\lambda)\) holds for every
nonconstant smooth real-valued function \(\phi\) of period one.
\end{theorem}

In Section~\ref{jet:section} we varied the past while keeping the future
fixed. Here the future may determine the entire past. As in
\S\ref{phys:arithmetic}, we translate the phases in a direction along
which the changes in the future coordinates decay exponentially.

The linearization of these phase translations naturally leads to 
weighted Weierstrass-type increments. We therefore introduce a family of such increments 
that is preserved under the operations used below.

\subsection{Phase translations and weighted increments}\label{conj:setup}

Let \(\beta_+,\beta_-\) be algebraic conjugates over \(\mathbb Q\), at
least one real, with
\[
 b=|\beta_+|>1,\qquad 0<\rho=|\beta_-|<1.
\]
We call \((1/\beta_-,1/\beta_+)\) the \emph{reciprocal pair}.
For \(b^{-1}<\lambda<1\), write
\[
 \alpha=-\log_b\lambda,\qquad \omega=-\log_b\rho.
\]
For the reciprocal pair, the corresponding exponent is
$-\log_{1/\rho}(1/b)=1/\omega$.

We extend \(\mathbf q_b\) and \(K_b\) to complex parameters.
For \(\kappa\in\mathbb C\setminus\{0\}\), define
\(\mathbf q_\kappa\colon\mathbb C\to\mathbb T^{\mathbb Z}\) and \(K_\kappa\) by
\[
 \mathbf q_\kappa(y)
 =\bigl(\operatorname{Re}(\kappa^j y)\bmod 1\bigr)_{j\in\mathbb Z},\qquad
 K_\kappa=\overline{\mathbf q_\kappa(\mathbb C)}.
\]
For real \(\kappa\), \(\mathbf q_\kappa(y)=\mathbf q_\kappa(\operatorname{Re}y)\).
Put \(K=K_{\beta_+}\) and \(K^*=K_{1/\beta_-}\), and denote their
Haar probability measures by \(m_K\) and \(m_{K^*}\), respectively.
Write \((\mathcal S z)_j=z_{j+1}\) for the shift and
\((\mathcal R z)_j=z_{-j}\) for coordinate reversal.

\begin{lemma}\label{conj:common}
We have \(K=K_{\beta_-}\) and \(\mathcal R_*m_K=m_{K^*}\).
The shift \(\mathcal S\) is a mixing automorphism of \((K,m_K)\).
Moreover, if \(Z\sim m_K\), then
\[
(Z_i,Z_j)\sim m_{\mathbb T^2}
\qquad\text{for all }i\ne j.
\]
\end{lemma}

\begin{proof}
As in \eqref{phase:character},
\[
 K_\kappa^\perp
 =\{P\in\mathbb Z[X,X^{-1}]:P(\kappa)=0\}.
\]
Thus \(K=K_{\beta_-}\) by conjugacy and the double
annihilator theorem \cite[Proposition~38]{morris1977}.
Since
\[
\mathcal R\mathbf q_{\beta_-}(y)=\mathbf q_{1/\beta_-}(y),
\qquad
\mathcal S\mathbf q_{\beta_+}(y)=\mathbf q_{\beta_+}(\beta_+y),
\]
we have \(\mathcal R K=K^*\) and \(\mathcal S K=K\). Hence, by uniqueness of Haar probability measure,
\[
\mathcal R_*m_K=m_{K^*},\qquad \mathcal S_*m_K=m_K.
\]

By Haar orthogonality, \(\int_K\chi_P\,dm_K=\mathbf1_{\{P(\beta_+)=0\}}\).
Using \(\chi_P\circ\mathcal S^n=\chi_{X^nP}\) and \(|\beta_+|>1\),
we obtain for \(P_1,P_2\in\mathbb Z[X,X^{-1}]\)
\[
 \begin{aligned}
 \int_K\chi_{P_1}(\mathcal S^nz)\overline{\chi_{P_2}(z)}\,dm_K(z)
 &=\mathbf1_{\{\beta_+^nP_1(\beta_+)=P_2(\beta_+)\}}\\
 &\xrightarrow[n\to\infty]{}
 \mathbf1_{\{P_1(\beta_+)=0\}}\mathbf1_{\{P_2(\beta_+)=0\}}.
 \end{aligned}
\]
Since the \(\chi_P|_K\) span a dense subspace of \(L^2(m_K)\),
\(\mathcal S\) is mixing.

For \(n\in\mathbb Z\setminus\{0\}\) we have
\(\beta_+^n\notin\mathbb Q\), since otherwise conjugacy would give
\(\beta_+^n=\beta_-^n\), contrary to \(|\beta_+|\ne|\beta_-|\).
Thus for \(i\ne j\) and \(k,\ell\in\mathbb Z\),
\[
 \int_K\mathbf e(kz_i+\ell z_j)\,dm_K(z)
 =\mathbf1_{\{k\beta_+^i+\ell\beta_+^j=0\}}
 =\mathbf1_{\{k=\ell=0\}}.
\]
Hence \((Z_i,Z_j)\sim m_{\mathbb T^2}\) by uniqueness of Fourier coefficients.
\end{proof}

\emph{Weighted increments.}
Let \(f\) be a nonconstant smooth real-valued function of period one.
For \(c,d\in[-1,1]^{\mathbb Z}\) and \(z\in K\), define
\begin{equation}\label{conj:ray}
 F_z(x)=\sum_{j\in\mathbb Z}\lambda^jc_j
 \bigl[f(z_j+b^jd_jx)-f(z_j)\bigr].
\end{equation}
The series in \eqref{conj:ray} converges locally uniformly in \(x\),
uniformly in \(z,c,d\), since the summands are
\(O(\lambda^j\min\{1,b^j|x|\})\).
Similarly,
\begin{equation}\label{conj:holder}
 |F_z(x)-F_z(y)|
 \ll \sum_{j\in\mathbb Z}b^{-j\alpha}\min\{1,b^j|x-y|\}
 \ll |x-y|^\alpha.
\end{equation}

Write \(X_d(x)=(b^jd_jx\bmod1)_{j\in\mathbb Z}\).
For each \(N\in\mathbb N\) and \(0<\tau\le1\), define
\[
 \mathcal W_{N,\tau}\coloneqq
 \Bigl\{(c,d): X_d(\mathbb R)\subset K,\quad
 \max_{n\le j<n+N}|c_jd_j|\ge\tau\ \text{for all }n\in\mathbb Z\Bigr\}.
\]
The first condition allows us to translate the base point. The second
ensures that in every block of \(N\) consecutive scales at least one
term is \mbox{nondegenerate}.

\emph{Uniform occupation estimates.}
Rescaling shifts the weights, so we require the estimate
of \S\ref{phys:occupation} uniformly over each \(\mathcal W_{N,\tau}\).
For~\(s\in[0,1]\),~write
\[
 \mathsf{Occ}^{\mathrm{wt}}_s(f;\beta_+,\beta_-,\lambda)
\]
if for every \(N\in\mathbb N\) and \(0<\tau\le1\) with
\(\mathcal W_{N,\tau}\ne\varnothing\) we have
\begin{equation}\label{conj:occupation}
 \lim_{r\downarrow0}\sup_{(c,d)\in\mathcal W_{N,\tau}}
 m_K\{z:\mathcal O_1(F_z,r)>r^h\}=0
 \qquad(0<h<s).
\end{equation}

\begin{theorem}\label{conj:family}
Let \(\beta_+,\beta_-\) be algebraic conjugates over \(\mathbb Q\),
at least one real, with \(0<|\beta_-|<1<|\beta_+|=b\).
Then for every \(b^{-1}<\lambda<1\) and every nonconstant smooth
real-valued function \(f\) of period one,
\[
 \mathsf{Occ}^{\mathrm{wt}}_1(f;\beta_+,\beta_-,\lambda)
 \text{ holds}.
\]
\end{theorem}

Taking \(\beta_+=b\), \(f=\phi\) and \(c_j=d_j=1\) gives
\(F_z=\Delta_z^\phi\) and \(\mathcal O_1(F_z,r)=2\mu_z^\phi([-r,r])\).
Thus Theorem~\ref{conj:family} implies Theorem~\ref{conj:physical}.

\emph{The critical occupation exponent.}
For \(0<\alpha<1\), define
\[
 s_{\mathrm{occ}}(\alpha)
 :=\sup\bigl\{s\in[0,1]:
 \mathsf{Occ}^{\mathrm{wt}}_s(f;\beta_+,\beta_-,b^{-\alpha})
 \text{ holds for all }f\bigr\},
\]
where \(f\) ranges over all nonconstant functions in
\(C^\infty(\mathbb T;\mathbb R)\).
Write \(s_{\mathrm{occ}}^*(\alpha)\) for the corresponding
exponent for the reciprocal pair.
Thus Theorem~\ref{conj:family}
is equivalent to
\[
 s_{\mathrm{occ}}(\alpha)=1\qquad(0<\alpha<1).
\]

\emph{Phase translations.}
Let \(\zeta=\beta_-/\rho\) and choose a unit complex number \(w\) such that
\(e_j:=\operatorname{Re}(w\zeta^j)\ne0\) for all \(j\in\mathbb Z\).
Put
\[
 U(v)=\mathbf q_{\beta_-}(wv)=(\rho^je_jv\bmod1)_{j\in\mathbb Z}\in K.
\]
Let \(Z\sim m_K\). By Haar invariance, \(Z+U(V)\sim m_K\) whenever
\(V\) is independent of \(Z\). 

To see how the graph of \(F_z\) changes under a phase translation,
consider the difference
\begin{equation}\label{conj:mixed}
 (\Delta_{U(v)}F)_z(x)
 \coloneqq F_{z+U(v)}(x)-F_z(x)
 =\sum_{j\in\mathbb Z}\lambda^jc_j
 \Delta_{b^jd_jx}\Delta_{\rho^je_jv}f(z_j).
\end{equation}
For bounded \(x,v\), the \(x\)- and \(v\)-derivatives of the
\(j\)th summand in \eqref{conj:mixed} are respectively
\[
 O\bigl((b\lambda)^j\min\{1,\rho^j\}\bigr)
 \quad\text{and}\quad
 O\bigl((\lambda\rho)^j\min\{1,b^j\}\bigr).
\]
If \(\alpha+\omega>1\), differentiating at \(x=0\) gives a weighted
increment of \(f'\) for the reciprocal pair with exponent
\((1-\alpha)/\omega\). If \(\alpha+\omega<1\), differentiating at
\(v=0\) gives one for the original pair with exponent \(\alpha+\omega\).

In either case, occupation estimates for the derivative
yield occupation estimates for the original increment.

\begin{proposition}\label{conj:transfer}
\begin{enumerate}[label=\textup{(\roman*)},leftmargin=*,beginpenalty=10000]
\item\label{conj:reciprocal}
If \(\alpha+\omega>1\), then
\[
 \alpha s_{\mathrm{occ}}(\alpha)\ge
 \min\left\{\alpha,s_{\mathrm{occ}}^*\left(\frac{1-\alpha}{\omega}\right)\right\}.
\]
\item\label{conj:diffgain}
If \(\alpha+\omega<1\), then
\[
 \alpha s_{\mathrm{occ}}(\alpha)\ge\min\{\alpha,(\alpha+\omega)s_{\mathrm{occ}}(\alpha+\omega)\}.
\]
\end{enumerate}
\end{proposition}

To start the iteration we need a positive lower bound independent of \(s_{\mathrm{occ}}^*\).
\par\nopagebreak
\begin{proposition}\label{conj:half}
If \(\alpha+\omega>1\), then \(s_{\mathrm{occ}}(\alpha)\ge1/2\).
\end{proposition}

When \(\alpha+\omega=1\), neither derivative bound is summable. 
We use the fluctuations of the partial sums of the mixed
derivatives to estimate occupation times directly.
\par\nopagebreak
\begin{proposition}\label{conj:critical}
If \(\alpha+\omega=1\), then \(s_{\mathrm{occ}}(\alpha)=1\).
\end{proposition}

\begin{proof}[Proof of Theorem~\ref{conj:family}]
We first show that
\begin{equation}\label{conj:uniform-bound}
 \alpha s_{\mathrm{occ}}(\alpha)\ge
 \min\left\{\alpha,\inf_{0<t<1}s_{\mathrm{occ}}^*(t)\right\}
 \qquad(0<\alpha<1).
\end{equation}
If \(\alpha+\omega>1\), this follows from
Proposition~\ref{conj:transfer}\ref{conj:reciprocal}, since
\(0<(1-\alpha)/\omega<1\). If \(\alpha+\omega=1\), it follows from
Proposition~\ref{conj:critical}.
If \(\alpha+\omega<1\), choose \(n\in\mathbb N\) with
\(1-\omega\le\alpha+n\omega<1\).
Iterating Proposition~\ref{conj:transfer}\ref{conj:diffgain} \(n\) times
and using the preceding cases at \(\alpha+n\omega\) gives
\[
 \alpha s_{\mathrm{occ}}(\alpha)\ge\min\{\alpha,(\alpha+n\omega)s_{\mathrm{occ}}(\alpha+n\omega)\}
 \ge\min\left\{\alpha,\inf_{0<t<1}s_{\mathrm{occ}}^*(t)\right\}.
\]

Suppose \(\omega\ge1\). Since \(t+\omega>1\) for all \(0<t<1\),
Proposition~\ref{conj:half} gives \(\inf_{0<t<1}s_{\mathrm{occ}}(t)\ge1/2\).
Applying \eqref{conj:uniform-bound} to the reciprocal pair, we obtain
\(s_{\mathrm{occ}}^*(t)\ge\min\{1,1/(2t)\}\) for \(0<t<1\).
Proposition~\ref{conj:transfer}\ref{conj:reciprocal} now yields
\[
 \alpha s_{\mathrm{occ}}(\alpha)
 \ge\min\left\{\alpha,s_{\mathrm{occ}}^*\left(\frac{1-\alpha}{\omega}\right)\right\}
 \ge\min\left\{\alpha,\frac{\omega}{2(1-\alpha)}\right\}
 =\alpha,
\]
since \(\alpha(1-\alpha)\le1/4<\omega/2\). Hence \(s_{\mathrm{occ}}\equiv1\).

If \(0<\omega<1\), the reciprocal pair has parameter \(1/\omega>1\).
The preceding case gives \(s_{\mathrm{occ}}^*\equiv1\), so \eqref{conj:uniform-bound}
implies \(s_{\mathrm{occ}}\equiv1\).
\end{proof}

\subsection{Transfer of occupation estimates}\label{conj:transfer-proof}

Fix \(f\) as in Theorem~\ref{conj:family} and
\((c,d)\in\mathcal W_{N,\tau}\).

\emph{Linearization.}
For \(\alpha+\omega>1\), put \(\gamma=(b\lambda)^{-1}=\rho^{(1-\alpha)/\omega}\).
Differentiating \eqref{conj:mixed} in \(x\) at \(x=0\) and setting
\(i=-j\) gives
\[
 \left.\partial_x(\Delta_{U(v)}F)_z(x)\right|_{x=0}
 =F^*_{\mathcal Rz}(v)\coloneqq
 \sum_{i\in\mathbb Z}\gamma^i c_{-i}d_{-i}
 \Delta_{\rho^{-i}e_{-i}v}f'(z_{-i}).
\]
Since \(\mathcal R K=K^*\), this defines \(F^*_{z'}\) for every
\(z'\in K^*\). For \(\alpha+\omega<1\), differentiating in \(v\) at \(v=0\) gives
\[
 \left.\partial_v(\Delta_{U(v)}F)_z(x)\right|_{v=0}
 =Y_z(x)\coloneqq\sum_{j\in\mathbb Z}(\lambda\rho)^jc_je_j
 \Delta_{b^jd_jx}f'(z_j).
\]
In both cases the new weights are admissible. Indeed,
\(\mathcal R U(v)\in K^*\) and \(X_d(x)\in K\), and for some
\(\eta_N>0\) depending only on \(N,\zeta,w\) we have
\begin{equation}\label{conj:product-window}
 \max_{n\le j<n+2N}|c_jd_je_j|\ge\tau\eta_N\qquad(n\in\mathbb Z).
\end{equation}

\begin{lemma}\label{conj:linearization}
For some \(\eta>0\) depending only on \(\alpha,\omega\),
\[
 (\Delta_{U(v)}F)_z(x)=
 \begin{cases}
 xF^*_{\mathcal Rz}(v)
 +O\bigl(|x|^{1+\eta}|v|^{(1-\alpha+\eta)/\omega}\bigr), & \alpha+\omega>1,\\[2pt]
 vY_z(x)
 +O\bigl(|v|^{1+\eta}|x|^{\alpha+\omega(1+\eta)}\bigr), & \alpha+\omega<1,
 \end{cases}
\]
uniformly for \(z\in K\), \(|x|\le2\), \(|v|\le1\) and
\((c,d)\in\mathcal W_{N,\tau}\).
\end{lemma}

\begin{proof}
Since
\[
 \Delta_k\Delta_h f(y)-h\Delta_k f'(y)
 =\int_0^h\Delta_t\Delta_k f'(y)\,dt
\]
and \(\|\Delta_k f'\|_{C^1}\ll\min\{1,|k|\}\),
we obtain, for every \(0<\eta\le1\),
\[
 \|\Delta_k\Delta_h f-h\Delta_k f'\|_\infty
 \ll |h|\min\{1,|h|\}\min\{1,|k|\}
 \le |h|^{1+\eta}\min\{1,|k|\}.
\]
In the \(j\)th summand of \eqref{conj:mixed}, put \(h=b^jd_jx\)
and \(k=\rho^je_jv\). If \(\alpha+\omega>1\), choose \(\eta\) so that
\(1-\alpha+\eta<\omega\). The linear term is \(xF^*_{\mathcal Rz}(v)\)
and the remainder is bounded by a constant times
\[
 |x|^{1+\eta}\sum_j b^{j(1-\alpha+\eta)}\min\{1,\rho^j|v|\}
 \ll |x|^{1+\eta}|v|^{(1-\alpha+\eta)/\omega}.
\]
The last estimate follows as in \eqref{conj:holder},
with base \(1/\rho\) after reversing the indices.

If \(\alpha+\omega<1\), choose \(\eta\) so that \(\alpha+\omega(1+\eta)<1\).
Interchanging \(h\) and \(k\) gives the linear term \(vY_z(x)\)
and a remainder bounded by a constant times
\[
 |v|^{1+\eta}\sum_j b^{-j(\alpha+\omega(1+\eta))}\min\{1,b^j|x|\}
 \ll |v|^{1+\eta}|x|^{\alpha+\omega(1+\eta)}.\qedhere
\]
\end{proof}

\emph{Recentering and rescaling.}
The class \(\mathcal W_{N,\tau}\) is invariant under shifts
\(c^{[n]}_j=c_{j+n}\), \(d^{[n]}_j=d_{j+n}\), since
\(X_{d^{[n]}}(x)=\mathcal S^n X_d(b^{-n}x)\).
Write \(F^{[n]}\) for the increment with shifted weights.
For \(n\in\mathbb Z\), reindexing by \(j=i+n\) gives
\begin{equation}\label{conj:recenter}
 \lambda^{-n}\bigl(F_z(x+b^{-n}y)-F_z(x)\bigr)
 =F^{[n]}_{\mathcal S^n(z+X_d(x))}(y).
\end{equation}
For fixed \(n\) with \(b^n\ge T\),
\(\mathcal O_T(F_z,v)\le b^n\mathcal O_1(F^{[-n]}_{\mathcal S^{-n}z},\lambda^n v)\).
Hence \(\mathsf{Occ}^{\mathrm{wt}}_s\) extends to \([-T,T]\), since
\(b^n(\lambda^n v)^{h'}\le v^h\) for \(0<h<h'<s\) and small \(v\).

Let \(z\sim m_K\) and \(u\sim\operatorname{Unif}[0,1]\) be independent,
and set \(Z=z+U(\rho^mu)\) for \(m\ge1\). By Haar invariance and
\eqref{conj:recenter},
\[
 F_Z\overset{\rm law}=F_z,\qquad
 b^{n\alpha}\bigl(F_z(x+b^{-n}\cdot)-F_z(x)\bigr)
 \overset{\rm law}=F_z^{[n]}\qquad(x\in\mathbb R,\ n\in\mathbb N_0).
\]
For fixed \(f,N,\tau\), shift invariance of \(\mathcal W_{N,\tau}\)
therefore gives the stationarity and scaling hypotheses of
Proposition~\ref{projection:gain}. In both cases take
\[
 F=F_Z,\qquad \bar F=F_z,\qquad \mathcal H=\sigma(z),\qquad
 \kappa=1/(1+\eta),
\]
where \(\eta\) is as in Lemma~\ref{conj:linearization}.

For \(J=[0,1]\) or \(J=[-1,2]\), let \(\nu=\psi_*L_J\), where \(L_J\)
is normalized Lebesgue measure on \(J\). Since \(|J|\ge1\) and
\(J-J\subset[-3,3]\),
\[
 \nu(I_v(\psi(a)))\le\mathcal O_3(\psi(a+\cdot)-\psi(a),v)
 \qquad(a\in J).
\]
If \(\psi\) has stationary increments and \(\psi(0)=0\), Fubini's theorem gives
\[
 \mathbb E\bigl[\nu\{y:\nu(I_v(y))>v^h\}\bigr]
 \le\mathbb P\{\mathcal O_3(\psi,v)>v^h\}.
\]

\begin{proof}[Proof of Proposition~\ref{conj:transfer}\ref{conj:reciprocal}]
Suppose \(\alpha+\omega>1\) and put
\(t=s_{\mathrm{occ}}^*((1-\alpha)/\omega)\).
Choose \(m\) with \(\delta=\gamma^m\asymp r^\kappa\) and put
\(\psi=(F^*)^{[m]}_{\mathcal S^m\mathcal Rz}\).
By Lemma~\ref{conj:linearization} and \eqref{conj:recenter} for the
reciprocal pair, uniformly on \([-1,2]\),
\begin{equation}\label{conj:projection-expansion}
 F_Z(x)-F_z(x)
 =xF^*_{\mathcal Rz}(\rho^mu)+O(b^{-m(1-\alpha+\eta)})
 =\delta x\psi(u)+O(r),
\end{equation}
since \(b^{-m(1-\alpha+\eta)}\le\delta^{1+\eta}\asymp r\).
Take \(H(x)=x\) and \(\Theta=\psi(u)\).
By \eqref{conj:holder}, \(|\Theta|\ll1\), and independence gives
\(\operatorname{Law}(\Theta\mid z)=\psi_*L_{[0,1]}\).

By \(\mathcal S^m\mathcal Rz\sim m_{K^*}\) and \eqref{conj:product-window},
\(\psi\) has stationary increments and weights in
\(\mathcal W_{2N,\tau\eta_N}\) for the reciprocal pair.
Since \(f'\) is nonconstant, the definition of \(t\) gives
\[
 \sup_{(c,d)\in\mathcal W_{N,\tau}}\sup_{m\ge1}
 \mathbb P\{\mathcal O_3(\psi,v)>v^h\}=o(1)\qquad(0<h<t).
\]
Thus \(\operatorname{Law}(\Theta\mid z)\) satisfies
\eqref{projection:concentration}. Applying Proposition~\ref{projection:gain}
with \(\beta=1\) for arbitrary \(f,N,\tau\) gives
\[
 s_{\mathrm{occ}}(\alpha)\ge\min\{1,t/\alpha\}.\qedhere
\]
\end{proof}

\begin{proof}[Proof of Proposition~\ref{conj:transfer}\ref{conj:diffgain}]
Suppose \(\alpha+\omega<1\) and put \(t=s_{\mathrm{occ}}(\alpha+\omega)\).
Choose \(m\) with \(\delta=\rho^m\asymp r^\kappa\).
By Lemma~\ref{conj:linearization}, uniformly on \([-1,2]\),
\begin{equation}\label{conj:projection-data}
 F_Z(x)-F_z(x)=\delta uY_z(x)+O(\delta^{1+\eta})
 =\delta uY_z(x)+O(r).
\end{equation}
Take \(H=Y_z\) and \(\Theta=u\), whose conditional law given \(z\)
is uniform on \([0,1]\). Since \(\lambda\rho=b^{-(\alpha+\omega)}\),
\eqref{conj:holder} gives
\[
 |Y_z(x)-Y_z(y)|\ll |x-y|^{\alpha+\omega}.
\]
By \eqref{conj:recenter} and \eqref{conj:product-window}, \(Y_z\)
has stationary increments and weights in \(\mathcal W_{2N,\tau\eta_N}\).
The definition of \(t\) gives
\[
 \sup_{(c,d)\in\mathcal W_{N,\tau}}
 \mathbb P\{\mathcal O_3(Y_z,v)>v^h\}=o(1)\qquad(0<h<t).
\]
Thus \((Y_z)_*L_{[-1,2]}\) satisfies \eqref{projection:concentration}.
Applying Proposition~\ref{projection:gain} with \(\beta=\alpha+\omega\)
for arbitrary \(f,N,\tau\) gives
\[
 s_{\mathrm{occ}}(\alpha)\ge\min\{1,(\alpha+\omega)t/\alpha\}.\qedhere
\]
\end{proof}

\subsection{A positive lower bound}\label{conj:distinct}

To obtain a lower bound independent of \(s_{\mathrm{occ}}^*\) when \(\alpha+\omega>1\),
we compare two translates of the same increment with independently
chosen phase parameters. We first show that the expected time \(F_z\) spends in
\([-\epsilon,\epsilon]\) tends to zero as \(\epsilon\downarrow0\),
uniformly in the weights.

\begin{lemma}\label{conj:zero-set}
For every \(0<\alpha<1\),
\[
 \lim_{\epsilon\downarrow0}
 \sup_{(c,d)\in\mathcal W_{N,\tau}}
 \int_{-1}^1 m_K\{z:|F_z(t)|\le\epsilon\}\,dt=0.
\]
\end{lemma}

\begin{proof}
Fix \((c,d)\in\mathcal W_{N,\tau}\) and put
\[
 A=\{(z,t)\in K\times[-1,1]:F_z(t)=0\},\qquad
 \nu=m_K\otimes\mathcal L^1.
\]
Since
\[
 F_z(h)=F_z(t)-F_{z+X_d(h)}(t-h)=0
 \quad\text{on } A\cap\bigl(A-(X_d(h),-h)\bigr),
\]
\eqref{conj:holder} and continuity of translations in \(L^1(\nu)\) give
\[
 |h|^{-2\alpha}\int_A |F_z(h)|^2\,d\nu
 \ll \nu\bigl(A\setminus\bigl(A-(X_d(h),-h)\bigr)\bigr)
 \xrightarrow[h\to0]{}0.
\]

The class \(\mathcal W_{N,\tau}\) is closed in the product topology,
hence compact, and \eqref{conj:ray} gives a continuous map
\((c,d)\mapsto F\) into \(C(K\times[-1,1])\).
By the block condition, along a subsequence \(n\to\infty\),
\[
 (c^{[n]},d^{[n]})\to(\widetilde c,\widetilde d),\qquad
 |\widetilde c_0\widetilde d_0|\ge\tau,\qquad
 F^{[n]}\to\widetilde F\quad\text{uniformly}.
\]
Choose \(0<u<1\) with \(\Delta_{\widetilde d_0u}f\not\equiv0\).
Taking \(h=b^{-n}u\) and using \eqref{conj:recenter}, then mixing
and orthogonality (Lemma~\ref{conj:common}), we obtain
\[
 \begin{aligned}
 0&=\lim_{n\to\infty}\lambda^{-2n}\int_A |F_z(b^{-n}u)|^2\,d\nu\\
 &=\lim_{n\to\infty}\int_A |F^{[n]}_{\mathcal S^n z}(u)|^2\,d\nu\\
 &=\lim_{n\to\infty}\int_K |\widetilde F_{\mathcal S^n z}(u)|^2
 \left(\int_{-1}^1\mathbf1_A(z,t)\,dt\right)dm_K(z)\\
 &=\nu(A)\int_K|\widetilde F_z(u)|^2\,dm_K(z)\\
 &\ge \nu(A)|\widetilde c_0|^2\|\Delta_{\widetilde d_0u}f\|_{L^2(\mathbb T)}^2.
 \end{aligned}
\]
Hence \(\nu(A)=0\).

Finally,
\[
 \int_{-1}^1 m_K\{z:|F_z(t)|\le\epsilon\}\,dt
 \le \int_{K\times[-1,1]}(2-|F_z(t)|/\epsilon)_+\,d\nu
 \downarrow 0
 \qquad(\epsilon\downarrow0).
\]
The right-hand side is continuous in the weights, so the convergence
is uniform by Dini's theorem.
\end{proof}

\begin{proof}[Proof of Proposition~\ref{conj:half}]
Let \(\alpha+\omega>1\), \(0<h<1/2\) and \(\kappa>0\). Put
\[
 E=\{z:\mathcal O_1(F_z,r)>r^h\},\quad
 E_v=\{z\in E:z+U(v)\in E,\ |F^*_{\mathcal R z}(v)|>\kappa\}.
\]
By Cauchy--Schwarz, Haar invariance and \(\mathcal R_*m_K=m_{K^*}\),
\[
 \begin{aligned}
 m_K(E)^2
 &\le\int_K\left(\int_0^1\mathbf1_E(z+U(u))\,du\right)^2dm_K(z)\\
 &=\int_{-1}^1(1-|v|)\,m_K\bigl(E\cap(E-U(v))\bigr)\,dv\\
 &\le\int_{-1}^1m_{K^*}\{z':|F^*_{z'}(v)|\le\kappa\}\,dv
 +\sup_{|v|\le1}m_K(E_v).
 \end{aligned}
\]
Since the weights of \(F^*\) lie in \(\mathcal W_{2N,\tau\eta_N}\),
Lemma~\ref{conj:zero-set} for the reciprocal pair gives uniform convergence
of the last integral to zero as \(\kappa\downarrow0\).
It remains to prove \(m_K(E_v)\ll_\kappa r^{1-2h}\) uniformly for \(|v|\le1\).

Fix \(|v|\le1\) and set \(g=(\Delta_{U(v)}F)_z\) for \(z\in K\).
By \eqref{conj:recenter} and Lemma~\ref{conj:linearization}, for \(x,y\in[0,1]\),
\[
 g(y)-g(x)
 =(\Delta_{U(v)}F)_{z+X_d(x)}(y-x)
 =(y-x)F^*_{\mathcal R(z+X_d(x))}(v)+O(|y-x|^{1+\eta}).
\]
For \(\delta=\delta(\kappa)\in(0,1]\) sufficiently small and
\(x,y\in[0,\delta]\), the condition \(z+X_d(x)\in E_v\) therefore implies
\(|g(y)-g(x)|\ge\tfrac12\kappa|y-x|\). Hence for every \(a\in\mathbb R\),
\[
 \operatorname{diam}\{x\in[0,\delta]:z+X_d(x)\in E_v,\ |g(x)-a|\le2r\}
 \le 8r/\kappa.
\]

For \(x\in[0,\delta]\) with \(z+X_d(x)\in E_v\), recentering at \(x\) gives
\[
 \begin{aligned}
 r^{2h}
 &< \mathcal O_1(F_{z+X_d(x)},r)\,
       \mathcal O_1(F_{z+X_d(x)+U(v)},r)\\
 &\le\int_{[-1,2]^2}
 \mathbf1_{\{|F_{z+U(v)}(s)-F_z(t)-g(x)|\le2r\}}\,ds\,dt.
 \end{aligned}
\]
Integrating over these \(x\) and then over \(z\), we obtain by Haar
invariance and the diameter bound with \(a=F_{z+U(v)}(s)-F_z(t)\)
\[
 \delta r^{2h}m_K(E_v)
 =r^{2h}\int_K\int_0^\delta\mathbf1_{E_v}(z+X_d(x))\,dx\,dm_K(z)
 \le 9\cdot\frac{8r}{\kappa}.
\]
Since \(1-2h>0\), letting \(r\downarrow0\) and then \(\kappa\downarrow0\)
gives \(m_K(E)\to0\) uniformly in the weights. Thus \(s_{\mathrm{occ}}(\alpha)\ge1/2\).
\end{proof}

\subsection{The critical case}\label{conj:closure}

Assume \(\alpha+\omega=1\). Since \(b\lambda\rho=1\), the \(j\)th term
in \eqref{conj:mixed} has mixed derivative \(c_jd_je_jf''(z_j)\) at
the origin. Write
\[
 S_{k,q}(z)=\sum_{j=k}^{q-1}c_jd_je_jf''(z_j)\quad(k\le q),\qquad S_{q,q}=0.
\]
For \(0<|t|\le1\), define \(q=q(t)\in\mathbb N\) by \(b^{-q}<|t|\le b^{1-q}\).

\begin{lemma}\label{conj:critical-expansion}
There is a constant \(C>0\) such that
\begin{equation}\label{conj:critical-lin}
 \left|\frac{F_{z+U(v)}(t)-F_z(t)}{tv}-S_{-i,q}(z)\right|\le C
\end{equation}
for all \(z\in K\), \((c,d)\in\mathcal W_{N,\tau}\), \(0<|t|\le1\),
\(i\in\mathbb N_0\) and \(\tfrac12\rho^{i+1}<|v|\le\rho^i\).
\end{lemma}

\begin{proof}
By the fundamental theorem of calculus,
\[
 \|\Delta_k\Delta_h f\|_\infty\ll\min\{|h|,|k|\},\qquad
 \|\Delta_k\Delta_h f-hkf''\|_\infty\ll |hk|(|h|+|k|).
\]
Since \(\lambda^j(b^jd_jt)(\rho^je_jv)=tv\,d_je_j\), the second bound
on \(-i\le j<q\) and the first on the two tails of \eqref{conj:mixed} give
\begin{align*}
 \left|\frac{(\Delta_{U(v)}F)_z(t)}{tv}-S_{-i,q}(z)\right|
 &\ll \frac1{|v|}\sum_{j<-i}\rho^{-j}
 +\sum_{j=-i}^{q-1}(b^j|t|+\rho^j|v|)
 +\frac1{|t|}\sum_{j\ge q}b^{-j}\\
 &\ll \frac{\rho^{i+1}}{|v|}+b^{q-1}|t|+\rho^{-i}|v|
       +\frac{b^{-q}}{|t|}\ll1.\qedhere
\end{align*}
\end{proof}

Since \(S_{-i,q}=S_{-i,0}+S_{0,q}\), \eqref{conj:critical-lin} gives
\[
 |F_z(t)|,\ |F_{z+U(v)}(t)|\le r
 \quad\Longrightarrow\quad
 |S_{-i,0}(z)+S_{0,q}(z)|\le C+\frac{2r}{|tv|}.
\]

\begin{lemma}\label{conj:spreading}
For each \(L>0\) there are Borel sets \(G_n\subset K\), depending on
the weights, such that
\[
 m_K(G_n^c)=o(1),\qquad
 \sup_{z\in G_n}\sup_{y\in\mathbb R}
 \#\{0\le i<n:|S_{-i,0}(z)-y|\le L\}=o(n)
\]
uniformly over \(\mathcal W_{N,\tau}\).
\end{lemma}

\begin{proof}
The function \(f''\) has mean zero and \(\|f''\|_2>0\). Since
\eqref{conj:product-window} gives
\[
 \sum_{j=k}^{k+\ell-1}|c_jd_je_j|^2
 \ge(\tau\eta_N)^2\lfloor\ell/(2N)\rfloor,
\]
Lemma~\ref{conj:weighted-clt} implies
\[
 \sup_{\substack{k\in\mathbb Z\\ (c,d)\in\mathcal W_{N,\tau}}}
 m_K\{|S_{k,k+\ell}|\le2L\}\longrightarrow0
 \qquad(\ell\to\infty).
\]

For \(\epsilon_n>0\), put
\[
 G_n=\left\{z\in K:
 n+2\sum_{0\le i<j<n}\mathbf1_{\{|S_{-j,-i}(z)|\le2L\}}
 \le\epsilon_n^2n^2\right\}.
\]
Since \(S_{-j,0}-S_{-i,0}=S_{-j,-i}\) for \(i<j\), counting ordered
pairs gives
\[
 \sup_{y\in\mathbb R}
 \#\{0\le i<n:|S_{-i,0}(z)-y|\le L\}
 \le\epsilon_n n\qquad(z\in G_n).
\]
By Markov's inequality,
\[
 \begin{aligned}
 \epsilon_n^2 m_K(G_n^c)
 &\le \frac1n+\frac2{n^2}\sum_{0\le i<j<n}
 m_K\{|S_{-j,-i}|\le2L\}\\
 &=\frac1n+\frac2{n^2}\sum_{\ell=1}^{n-1}\sum_{i=0}^{n-\ell-1}
 m_K\{|S_{-i-\ell,-i}|\le2L\}\\
 &\le \frac1n+\frac2{n^2}\sum_{\ell=1}^{n-1}(n-\ell)
 \sup_{k,c,d}m_K\{|S_{k,k+\ell}|\le2L\}=o(1).
 \end{aligned}
\]
Taking \(\epsilon_n^3\) equal to this upper bound gives
\(m_K(G_n^c)\le\epsilon_n\to0\).
\end{proof}

\begin{proof}[Proof of Proposition~\ref{conj:critical}]
For \(0<r<1\), take \(n\) with \(\rho^n\le r<\rho^{n-1}\) and
let \(G_n\) be given by Lemma~\ref{conj:spreading} with
\(L=C+4/\rho\), where \(C\) is as in \eqref{conj:critical-lin}.
For \(r<|t|\le1\), choose \(1\le m\le n\) with
\(\rho^m\le r/|t|<\rho^{m-1}\). Write
\[
 z(u)=z+U(u),\qquad
 E=E(z,t)=\{u\in[0,1]:z(u)\in G_n,\ |F_{z(u)}(t)|\le r\}.
\]
By Haar invariance,
\[
 m_K\{z\in G_n:|F_z(t)|\le r\}=\int_K |E(z,t)|\,dm_K(z).
\]

Fix \(z\) with \(|E|>0\) and put \(I_0=[0,1]\), \(M=\lceil\rho^{-1}\rceil\).
For \(0\le i<m\), choose a closed subinterval \(I_{i+1}\subset I_i\)
of length \(\rho^{i+1}\) such that
\[
 |E\cap I_{i+1}|
 =\max_{\substack{I\subset I_i\\ |I|=\rho^{i+1}}}|E\cap I|
 \ge M^{-1}|E\cap I_i|.
\]

Fix \(u_0\in E\cap I_m\). If \(|E\cap I_{i+1}|<|E\cap I_i|\),
then \(\operatorname{diam}(E\cap I_i)>\rho^{i+1}\) by maximality.
Hence some \(u\in E\cap I_i\) satisfies
\(\tfrac12\rho^{i+1}<|u-u_0|\le\rho^i\).
Applying \eqref{conj:critical-lin} at \(z(u_0)\) with \(v=u-u_0\)
and using \(r/|t|<\rho^{m-1}\le\rho^i\), we obtain
\[
 |S_{-i,q}(z(u_0))|
 \le C+\frac{2r}{|t|\,|u-u_0|}\le C+4/\rho=L.
\]
Since \(z(u_0)\in G_n\), Lemma~\ref{conj:spreading} gives
\[
 \begin{aligned}
 &\#\{0\le i<m:|E\cap I_{i+1}|<|E\cap I_i|\}\\
 &\qquad\le\#\{0\le i<n:|S_{-i,0}(z(u_0))+S_{0,q}(z(u_0))|\le L\}
 =o(n).
 \end{aligned}
\]
Consequently, uniformly in \(z,t\) and the weights,
\[
 |E|=|E\cap I_m|\prod_{i=0}^{m-1}
 \frac{|E\cap I_i|}{|E\cap I_{i+1}|}
 \le \rho^m M^{o(n)}\le\frac r{|t|}\exp(o(n)).
\]

Integrating in \(t\) and using \(n\asymp\log(1/r)\), we obtain
\[
 \int_{G_n}\mathcal O_1(F_z,r)\,dm_K(z)
 \le 2r+2r\exp(o(n))\log(1/r)\le r^{1-o(1)}.
\]
Thus for every \(0<h<1\), Markov's inequality gives
\[
 m_K\{z:\mathcal O_1(F_z,r)>r^h\}
 \le m_K(G_n^c)+r^{1-h-o(1)}=o(1)
\]
uniformly in the weights. This proves \(s_{\mathrm{occ}}(\alpha)=1\).
\end{proof}

\appendix

\section{Measure estimates and linear projections}\label{app:measures}

\subsection[A correlation estimate for rectangles]{A correlation estimate for rectangles}\label{app:rectangular-grids}

Fix \(r_1,\ldots,r_d>0\) and put \(Q=\prod_{i=1}^d[-r_i,r_i]\).
For a finite positive Borel measure \(\eta\) on \(\mathbb R^d\), put
\[
 \mathcal C_Q(\eta)=\int\eta(x+Q)\,d\eta(x).
\]
Write \(\|\eta\|=\eta(\mathbb R^d)\) and, for \(d=1\),
\(\mathcal C_r(\eta)=\mathcal C_{[-r,r]}(\eta)\).

\begin{lemma}\label{lem:grid}
If \(\nu\) is a finite positive Borel measure on \(\mathbb R^d\), \(0\le\eta\le\nu\) and \(t>0\), then
\begin{equation}\label{grid:heavy}
 \nu\{x:\nu(x+Q)>t\}
 \le (1+3^d)\|\nu-\eta\|+\frac{2}{t}\mathcal C_Q(\eta).
\end{equation}
\end{lemma}

\begin{proof}
Partition \(\mathbb R^d\) into the rectangles
\(R_k=\prod_{i=1}^d[k_ir_i,(k_i+1)r_i)\), \(k\in\mathbb Z^d\).
Put \(R_k^*=\bigcup_{|\ell-k|_\infty\le1}R_\ell\). Then
\[
 R_k\subset x+Q\subset R_k^*\qquad(x\in R_k).
\]
Put \(\rho=\nu-\eta\) and let \(H=\{x:\nu(x+Q)>t\}\). Write
\[
 H_1=\{x\in H:\eta(x+Q)>t/2\},\qquad H_2=H\setminus H_1.
\]
By Markov's inequality, \(\eta(H_1)\le (2/t)\mathcal C_Q(\eta)\).
For \(x\in R_k\cap H_2\),
\[
 \eta(R_k)\le\eta(x+Q)\le t/2<\rho(x+Q)\le\rho(R_k^*).
\]
Summing over the cells meeting \(H_2\) gives
\(\eta(H_2)\le\sum_k\rho(R_k^*)=3^d\|\rho\|\).
Now \eqref{grid:heavy} follows from \(\nu(H)\le\|\rho\|+\eta(H_1)+\eta(H_2)\).
\end{proof}

\subsection{A finite-scale projection estimate}\label{app:averaged-projection}

Let \(\pi_\theta(x,y)=y+\theta x\). The following lemma gives a finite-scale
estimate for the average correlation integral of \((\pi_\theta)_*\mu\)
with respect to a measure \(\sigma\) on the parameter space.
For a finite positive measure \(\eta\) on \(\mathbb R^d\),
\(d=1,2\), write
\[
 Q_r=[-r,r]^2,\qquad M_r(\eta)=\sup_{x\in\mathbb R^d}\eta(x+[-r,r]^d)
 \qquad(r>0).
\]

\begin{lemma}\label{lem:averaged-projections}
Let \(\mu\) and \(\sigma\) be finite positive Borel measures supported on \([-L,L]\times\mathbb R\)
and \([-L,L]\), respectively, where
\(L\ge1\). For any sequence of scales
\(1=v_0>v_1>\cdots>v_J=\varepsilon>0\), we have
\[
 \frac{1}{\varepsilon}
 \int\mathcal C_\varepsilon\bigl((\pi_\theta)_*\mu\bigr)\,d\sigma(\theta)
 {}\le C_L\sum_{j=1}^J M_{v_{j-1}}(\sigma)
       \frac{\mathcal C_{Q_{v_j}}(\mu)}{v_j^2}.
\]
\end{lemma}

\begin{proof}
We adapt Mattila's Fourier argument~\cite[proof of Theorem~5.6]{mattila2015}.
Write \(\widehat\eta(\xi)=\int e^{ip\cdot\xi}\,d\eta(p)\). We use the kernel
\[
 K(t)=\int_{-1}^1(1-|s|)e^{ist}\,ds
     =\left(\frac{\sin(t/2)}{t/2}\right)^2,\qquad K(0)=1.
\]
Applying \({\bf1}_{[-1,1]}\ll K\) to \(\pi_\theta(p-p')/\varepsilon\)
and using Fubini with \(u=s/\varepsilon\), we obtain
\[
 \frac1\varepsilon\int\mathcal C_\varepsilon((\pi_\theta)_*\mu)\,d\sigma(\theta)
 \ll\int_{|u|\le1/\varepsilon}\int|\widehat\mu(u\theta,u)|^2\,d\sigma(\theta)\,du.
\]

Partition the \(u\)-interval into \(I_1=[-1/v_1,1/v_1]\) and
\(I_j=\{u:1/v_{j-1}<|u|\le1/v_j\}\) for \(2\le j\le J\).
Put \(E=|\widehat\mu|^2+|\partial_1\widehat\mu|^2\).
By the one-dimensional Sobolev inequality,
\[
 |\widehat\mu(u\theta,u)|^2
 \ll\int_{|w-u\theta|\le1}E(w,u)\,dw.
\]
For \(j\ge2\) and \(u\in I_j\), the interval \(\{\theta:|w-u\theta|\le1\}\)
has radius \(1/|u|\le v_{j-1}\) and hence \(\sigma\)-mass at most \(M_{v_{j-1}}(\sigma)\).
For \(j=1\) we use \(\|\sigma\|\ll_L M_1(\sigma)\).
Moreover, \(|w-u\theta|\le1\) and \(|\theta|\le L\) imply \(|w|\le L|u|+1\).
Thus Fubini gives, with \(R=(L+1)/v_j\),
\[
 \int_{I_j}\int|\widehat\mu(u\theta,u)|^2\,d\sigma(\theta)\,du
 \ll_L M_{v_{j-1}}(\sigma)\int_{Q_R}E(\xi)\,d\xi.
\]

Since \(\partial_1\widehat\mu=i\widehat{p_1\mu}\), expanding the two squares gives
\[
 E(\xi)=\iint(1+p_1p'_1)e^{i(p-p')\cdot\xi}\,d\mu(p)\,d\mu(p').
\]
Applying \({\bf1}_{[-1,1]}\ll K\) in each frequency variable and using Fubini, we obtain
\[
 \begin{aligned}
 \int_{Q_R}E(\xi)\,d\xi
 &\ll\int_{\mathbb R^2}K(\xi_1/R)K(\xi_2/R)E(\xi)\,d\xi\\
 &=R^2\iint(1+p_1p'_1)\prod_{k=1}^2\widehat K\bigl(R(p_k-p'_k)\bigr)\,d\mu(p)\,d\mu(p')\\
 &\ll_L R^2\iint{\bf1}_{Q_{1/R}}(p-p')\,d\mu(p)\,d\mu(p')\\
 &=R^2\mathcal C_{Q_{1/R}}(\mu).
 \end{aligned}
\]
The last inequality follows from \(\widehat K(t)=2\pi(1-|t|)_+\)
and \(|1+p_1p'_1|\le1+L^2\) on \(\operatorname{supp}\mu\times\operatorname{supp}\mu\).
Now sum over \(j\), using \(1/R\le v_j\).
\end{proof}

\begin{unnumberedcorollary}
Let \(\mu,\sigma\) be as in Lemma~\ref{lem:averaged-projections},
with \(\|\mu\|\le1\). Put \(v_j=\varepsilon^{j/J}\) for \(0\le j\le J\),
where \(0<\varepsilon<1\) and \(J\ge2\) is an integer.
Suppose that for some \(B,w>0\),
\[
 M_{v_j}(\mu)M_{v_j}(\sigma)\le Bv_j^{1+w}
 \qquad(1\le j\le J).
\]
Then
\begin{equation}\label{projection:product-bound}
 \int\mathcal C_\varepsilon((\pi_\theta)_*\mu)\,d\sigma(\theta)
 \ll_{J,L}B\varepsilon^{\min\{1,w\}-1/J}.
\end{equation}
\end{unnumberedcorollary}

\begin{proof}
Since \(v_{j-1}/v_j=\varepsilon^{-1/J}\), covering an interval of
radius \(v_{j-1}\) by intervals of radius \(v_j\) gives
\(M_{v_{j-1}}(\sigma)\le2\varepsilon^{-1/J}M_{v_j}(\sigma)\).
Also \(\mathcal C_{Q_v}(\mu)\le\|\mu\|M_v(\mu)\le M_v(\mu)\).
Thus Lemma~\ref{lem:averaged-projections} gives
\begin{align*}
 \int\mathcal C_\varepsilon((\pi_\theta)_*\mu)\,d\sigma(\theta)
 &\ll_L\varepsilon^{1-1/J}
     \sum_{j=1}^J\frac{M_{v_j}(\mu)M_{v_j}(\sigma)}{v_j^2}\\
 &\le B\varepsilon^{1-1/J}\sum_{j=1}^J v_j^{w-1}
 \le JB\varepsilon^{\min\{1,w\}-1/J}.\qedhere
\end{align*}
\end{proof}

\subsection{From occupation times to correlation integrals}\label{app:coupling}

Fix \(T>0\), put \(I=[-T,1+T]\) and let \(L_I\) be normalized Lebesgue
measure on \(I\). Write
\[
 \mathcal O_T(X,\rho)=|\{u\in[-T,T]:|X(u)|\le\rho\}|,\qquad
 \pi_\theta(x,y)=y+\theta x,
\]
where \(|\cdot|\) denotes Lebesgue measure.

\begin{lemma}\label{projection:coupling}
Let \(X\) be a random element of \(C(I)\) such that
\[
 \bigl(X(x+u)-X(x)\bigr)_{|u|\le T}
 \overset{\rm law}=\bigl(X(u)\bigr)_{|u|\le T}
 \qquad(0\le x\le1).
\]
Suppose that for a random continuous curve \(P\colon I\to\mathbb R^2\),
a real random variable \(\Theta\) and a constant \(e\ge0\),
\[
 \|X-\pi_\Theta\circ P\|_{C(I)}\le e\qquad\text{almost surely}.
\]
Let \(\mathcal H\) be a \(\sigma\)-field with respect to which \(P\)
is measurable. For a random set \(E\subset I\) with
\(\mathcal H\otimes\mathcal B(I)\)-measurable indicator and an event
\(G\), define
\[
 \mu=P_*(L_I|_E),\qquad
 \sigma(D)=\mathbb P(G\cap\{\Theta\in D\}\mid\mathcal H)
 \quad(D\in\mathcal B(\mathbb R)).
\]
Then for all \(\rho,q>0\),
\[
 \begin{aligned}
 \mathbb P\{\mathcal O_T(X,\rho)>q\}
 &\ll_T \mathbb P(G^c)+\mathbb E[1-L_I(E)]\\
 &\quad+\frac1q\,\mathbb E\int
       \mathcal C_{\rho+2e}((\pi_\theta)_*\mu)\,d\sigma(\theta).
 \end{aligned}
\]
\end{lemma}

\begin{proof}
Put \(\nu=X_*L_I\), \(\eta=X_*(L_I|_E)\) and
\(D=\{y:\nu([y-\rho,y+\rho])>q/|I|\}\).
For \(0\le x\le1\), \(x+[-T,T]\subset I\), so
\[
 \mathcal O_T(X(x+\cdot)-X(x),\rho)>q
 \quad\Longrightarrow\quad X(x)\in D.
\]
Averaging over \(x\) and applying \eqref{grid:heavy} gives
\[
 \begin{aligned}
 \mathbb P\{\mathcal O_T(X,\rho)>q\}
 &=\int_0^1\mathbb P\{\mathcal O_T(X(x+\cdot)-X(x),\rho)>q\}\,dx\\
 &\le \mathbb P(G^c)+|I|\,\mathbb E[{\bf1}_G\nu(D)]\\
 &\ll_T \mathbb P(G^c)+\mathbb E[1-L_I(E)]
       +q^{-1}\mathbb E[{\bf1}_G\mathcal C_\rho(\eta)],
 \end{aligned}
\]
since \(\eta\le\nu\) and \(\|\nu-\eta\|=1-L_I(E)\).

For \(x,y\in E\),
\[
 |X(x)-X(y)|\le\rho
 \quad\Longrightarrow\quad
 |\pi_\Theta(P(x))-\pi_\Theta(P(y))|\le\rho+2e.
\]
Hence \(\mathcal C_\rho(\eta)\le\mathcal C_{\rho+2e}((\pi_\Theta)_*\mu)\).
Since \(\mu\) is \(\mathcal H\)-measurable, conditioning gives
\[
 \begin{aligned}
 \mathbb E[{\bf1}_G\mathcal C_\rho(\eta)\mid\mathcal H]
 &\le\mathbb E[{\bf1}_G\mathcal C_{\rho+2e}((\pi_\Theta)_*\mu)
               \mid\mathcal H]\\
 &=\int\mathcal C_{\rho+2e}((\pi_\theta)_*\mu)\,d\sigma(\theta).
 \end{aligned}
\]
Taking expectations completes the proof.
\end{proof}

\subsection{Square mass estimates}\label{app:square-mass}

\begin{lemma}\label{projection:time}
Let \(L_I\) be normalized Lebesgue measure on a bounded interval \(I\)
of positive length. Let \(H,Y\colon I\to\mathbb R\) be Borel functions
and \(E\subset I\) a Borel set. Fix \(0<a\le|I|\) and \(v>0\).
Suppose that for some \(L\ge0\),
\[
 |H(x)-H(y)|\le Lv\qquad(x,y\in I,\ |x-y|\le a).
\]
Let \(P,Q\ge0\) be such that for all \(x\in E\),
\[
 \begin{aligned}
 L_I\{y\in I:|H(y)-H(x)|\le(2+L)v\}&\le P,\\
 \bigl|\{y\in I:|y-x|\le a,\ |Y(y)-Y(x)|\le2v\}\bigr|&\le aQ.
 \end{aligned}
\]
Then \(M_v\bigl((H,Y)_*(L_I|_E)\bigr)\le2PQ\).
\end{lemma}

\begin{proof}
Fix a square \(D\) of side \(2v\) parallel to the coordinate axes.
Put \(D_0=\{x\in E:(H(x),Y(x))\in D\}\) and suppose \(D_0\ne\varnothing\).
Partition \(I\) into \(\lceil |I|/a\rceil\) equal intervals and let \(\mathcal B\) consist of those
meeting \(D_0\).

Fix \(x_0\in D_0\) and choose \(x_B\in B\cap D_0\) for each \(B\in\mathcal B\).
For \(y\in B\),
\[
 |H(y)-H(x_0)|\le |H(y)-H(x_B)|+|H(x_B)-H(x_0)|\le (L+2)v.
\]
Thus \(\sum_{B\in\mathcal B}|B|\le P|I|\). On each \(B\in\mathcal B\),
\[
 |B\cap D_0|\le
 \bigl|\{y\in I:|y-x_B|\le a,\ |Y(y)-Y(x_B)|\le2v\}\bigr|
 \le aQ\le 2Q|B|.
\]
It follows that
\[
 L_I(D_0)\le\frac{2Q}{|I|}\sum_{B\in\mathcal B}|B|\le2PQ.\qedhere
\]
\end{proof}

\subsection[Occupation estimates for conditional projections]{Occupation estimates for conditional projections}\label{sec:coupled-projections}

Fix \(I=[-1,2]\), \(b>1\), \(0<\alpha<\beta\le1\) and \(0<\kappa<1\).
Let \(F\) range over a family of continuous processes on \(\mathbb R\)
with stationary increments and \(F(0)=0\), closed in law under
\(F\mapsto b^\alpha F(b^{-1}\cdot)\).
For each small \(r>0\), suppose every \(F\) admits a realization with
\begin{equation}\label{projection:decomposition}
 \|F-\bar F-\delta\Theta H\|_{C(I)}\le Lr,\qquad
 \delta\asymp r^\kappa,
\end{equation}
where \(\delta>0\) is deterministic, \(\Theta\) is real-valued and \(\bar F,H\in C(I)\) are measurable
with respect to a \(\sigma\)-field \(\mathcal H\), \(|\Theta|+\|H\|_\infty\le L\)
and \(H\) is \(\beta\)-H\"older with constant \(L\).

Assume one of \(\eta=H_*L_I\) and
\(\sigma_0=\operatorname{Law}(\Theta\mid\mathcal H)\) has density bounded
by \(L\), and write \(\nu\) for the other. Here \(L_I\) is normalized
Lebesgue measure on \(I\). The bounds hold almost surely, with
\(L\ge1\) and the constants in \(\delta\asymp r^\kappa\) uniform in
\(F\) and \(r\).

\begin{proposition}\label{projection:gain}
Suppose that for some \(0\le t\le1\), uniformly in \(F,r\),
\begin{equation}\label{projection:concentration}
 \mathbb E\bigl[\nu\{y:\nu(I_v(y))>v^h\}\bigr]=o(1)
 \qquad(0<h<t,\ v\downarrow0).
\end{equation}
Then
\[
 \sup_F\mathbb P\{\mathcal O_1(F,r)>r^h\}=o(1)
 \qquad\bigl(0<h<\min\{1,\beta t/\alpha\},\ r\downarrow0\bigr).
\]
If \eqref{projection:concentration} holds with a uniform power bound
for each \(0<h<t\), so does the conclusion for each admissible \(h\).
\end{proposition}

\begin{proof}
Assume \(t>0\). Let \(s\) be the supremum of all \(s'\in[0,1]\) such that
\[\sup_F\mathbb P\{\mathcal O_1(F,r)>2r^{s'}\}=o(1),\]
with power-law
decay in the quantitative case. Fix any such \(s'\), \(0<t'<t\) and an integer
\(J\ge2\).

Put \(P=(H,\bar F/\delta)\), \(\varepsilon=(1+2L)r/\delta\) and
\(C=3+L^2b^\beta\). For each \(v=\varepsilon^{j/J}\), \(1\le j\le J\),
choose \(n\in\mathbb N_0\) and set \(a,w\) by
\[
 v^{1/\beta}\le a=b^{-n}<bv^{1/\beta},\qquad
 w=\delta v/a^\alpha\asymp\delta v^{1-\alpha/\beta}.
\]
Let \(E\subset I\) consist of all \(x\) satisfying at each scale
\begin{align*}
 \eta(I_{Cv}(H(x)))&\le(Cv)^{t'},\\
 \bigl|\{y\in I:|y-x|\le a,\ |\bar F(y)-\bar F(x)|\le2\delta v\}\bigr|
 &\le 2a(Cw)^{s'},
\end{align*}
and put
\[
 G=\bigcap_v\{\theta:\sigma_0(I_{Cv}(\theta))\le(Cv)^{t'}\},
 \qquad \mu=P_*(L_I|_E),\qquad \sigma=\sigma_0|_G.
\]
The indicators of \(E,G\) are jointly measurable with respect to
\(\mathcal H\) and the respective Borel fields.

For \(|x-y|\le a\) we have \(|H(x)-H(y)|\le Lb^\beta v\).
By Lemma~\ref{projection:time} with \(Y=\bar F/\delta\) and
\(I_v(y)\subset I_{2v}(\theta)\) for \(\theta\in I_v(y)\cap G\),
\begin{equation}\label{projection:product}
 \begin{aligned}
 M_v(\mu)M_v(\sigma)
 &\ll w^{s'}\min\{v^{t'},M_{Cv}(\eta)\}
             \min\{v^{t'},M_{Cv}(\sigma_0)\}\\
 &\ll w^{s'}v^{1+t'}\le\delta^{s'}v^{1+(1-\alpha/\beta)s'+t'},
 \end{aligned}
\end{equation}
since one of the measures has bounded density.

For \(|y-x|\le a\), \eqref{projection:decomposition} and \(v\ge\varepsilon\) give
\[
 |\bar F(y)-\bar F(x)|\le2\delta v
 \quad\Longrightarrow\quad
 |F(y)-F(x)|\le(2+L^2b^\beta)\delta v+2Lr\le C\delta v.
\]
Under \(y=x+au\) the last bound becomes
\(a^{-\alpha}|F(x+au)-F(x)|\le Cw\).
By stationarity of the increments, for each \(x\in I\),
\[
 a^{-\alpha}\bigl(F(x+a\cdot)-F(x)\bigr)
 \overset{\rm law}=b^{n\alpha}F(b^{-n}\cdot),
\]
and the right-hand side belongs in law to the family by the scaling
assumption. Since \(2LCv\le(Cv)^{t'}\) for small \(v\), Fubini's theorem gives
\[
 \begin{aligned}
 R&:=\mathbb E[1-L_I(E)]+\mathbb E[1-\sigma_0(G)]\\
 &\le\sum_v\mathbb E\bigl[\nu\{y:\nu(I_{Cv}(y))>(Cv)^{t'}\}\bigr]\\
 &\quad+\sum_v\sup_F\mathbb P\{\mathcal O_1(F,Cw)>2(Cw)^{s'}\}=o(1)
 \end{aligned}
\]
by \eqref{projection:concentration} and the choice of \(s'\).
In the quantitative case \(R\) decays as a power of \(r\), since
\(v\ll r^{(1-\kappa)/J}\) and \(w\le\delta\ll r^\kappa\).

Apply Lemma~\ref{projection:coupling} to \(X=F/\delta\) with
\(\rho=r/\delta\), \(e=Lr/\delta\) and the event \(\{\Theta\in G\}\).
By \eqref{projection:product-bound} and \eqref{projection:product},
\[
 \mathbb P\{\mathcal O_1(F,r)>r^h\}
 \ll R+r^{-h}\delta^{s'}
 \varepsilon^{\min\{1,(1-\alpha/\beta)s'+t'\}-1/J}.
\]
Since \(\delta\asymp r^\kappa\) and \(\varepsilon\asymp r^{1-\kappa}\),
the definition of \(s\) gives
\[
 s\ge\kappa s'+(1-\kappa)
 \left(\min\{1,(1-\alpha/\beta)s'+t'\}-1/J\right).
\]
Let \(s'\to s\) through admissible exponents, \(t'\uparrow t\) and \(J\to\infty\). Since \(\kappa<1\),
\[
 s\ge\min\{1,(1-\alpha/\beta)s+t\}
 \quad\Longrightarrow\quad s\ge\min\{1,\beta t/\alpha\}.
\]
This suffices since \(2r^{s'}\le r^h\) for \(h<s'\) and small \(r\).
\end{proof}

\section[Haar measure on the phase groups]{Haar measure on the phase groups}\label{app:haar}

\subsection[The conditional distribution of the past]{The conditional distribution of the past}\label{app:past}

We use the notation of Section~\ref{pred:past}.

\begin{proof}[Proof of Lemma~\ref{pred:stationarity}]
(i) For $k=(k_0,\ldots,k_{d-1})\in\mathbb Z^d$,
by \eqref{phase:character} and the orthogonality of characters on $K_b$,
\[
 \mathbb E\,\mathbf e(k\cdot X_0)
 =\int_{K_b}\mathbf e\left(\sum_{j=0}^{d-1}k_jz_j\right)\,dm_b(z)
 =\mathbf 1_{\{\sum_{j=0}^{d-1}k_jb^j=0\}}.
\]
Since $\deg P_b=d$, the numbers $1,b,\ldots,b^{d-1}$ are linearly
independent over $\mathbb Q$. Hence
\[
 \mathbb E\,\mathbf e(k\cdot X_0)=\mathbf 1_{\{k=0\}}.
\]
By uniqueness of Fourier coefficients, $X_0\sim m_{\mathbb T^d}$.

(ii) For $n\ge0$, let $G_n$ be the projection of $K_b$
onto the coordinates $j\ge-n$. For $n\ge1$, the restriction map
\[
 \pi_n\colon G_n\to G_0,\qquad
 (z_j)_{j\ge-n}\mapsto(z_j)_{j\ge0}
\]
is a surjective homomorphism. Each fibre of $\pi_n$ consists
of $p^n$ points, indexed by the words
$\mathbf u\in\Lambda^n$.
For every $h\in\ker\pi_n$, Haar invariance gives
\[
 (Z_j+h_j)_{j\ge-n}\stackrel{\mathrm{law}}{=}(Z_j)_{j\ge-n},
 \qquad h_j=0\quad(j\ge0).
\]
Hence, for any bounded Borel function $g$ on $\mathbb T^n$,
\[
 \begin{aligned}
 &\mathbb E\!\left[g(Z_{-1},\ldots,Z_{-n})\mid(Z_j)_{j\ge0}\right]\\
 &\quad=\mathbb E\!\left[
 p^{-n}\sum_{h\in\ker\pi_n}
 g(Z_{-1}+h_{-1},\ldots,Z_{-n}+h_{-n})
 \,\middle|\,(Z_j)_{j\ge0}\right]\\
 &\quad=p^{-n}\sum_{\mathbf u\in\Lambda^n}
 g\bigl((x_{-k}(x,\mathbf u)\bmod1)_{1\le k\le n}\bigr)\\
 &\quad=\int_\Sigma
 g\bigl((x_{-k}(x,\mathbf i)\bmod1)_{1\le k\le n}\bigr)
 \,d\mathbb P(\mathbf i).
 \end{aligned}
\]

(iii) By \textup{(i)} and \textup{(ii)}, under
$m_{\mathbb T^d}\otimes\mathbb P$,
\[
 (x_{-n},\ldots,x_{-1},x_0,\ldots,x_{d-1})\bmod1
 \stackrel{\mathrm{law}}{=}
 (Z_{-n},\ldots,Z_{d-1}).
\]
Taking the first $d$ coordinates and using the shift invariance
of $m_b$, we obtain
\[
 R_{\mathbf i|_n}x\bmod\mathbb Z^d
 \stackrel{\mathrm{law}}{=}
 (Z_{-n},\ldots,Z_{d-1-n})
 \stackrel{\mathrm{law}}{=}X_0
 \sim m_{\mathbb T^d}.
\]
Moreover, $R_{\mathbf i|_n}x$ depends only on
$x,i_1,\ldots,i_n$ and is therefore independent of
$\tau^n\mathbf i=(i_{n+1},i_{n+2},\ldots)$, which has law $\mathbb P$.

(iv) Fix $x\in\mathbb R^d$, $k\in\mathbb Z^d$ and
$\mathbf i\in\Sigma$. Put
\[
 \kappa_n=R_{\mathbf i'|_n}(x+k)-R_{\mathbf i|_n}x.
\]
Then $\kappa_0=k$ and
\[
 \kappa_{n+1}
 =\left(\frac{i'_{n+1}-i_{n+1}-a\cdot\kappa_n}{p},
 (\kappa_n)_0,\ldots,(\kappa_n)_{d-2}\right).
\]
Whenever $\kappa_n\in\mathbb Z^d$, the unique choice of $i'_{n+1}$
for which $\kappa_{n+1}\in\mathbb Z^d$ is
\[
 i'_{n+1}=(i_{n+1}+a\cdot\kappa_n)\bmod p.
\]
This determines $\mathbf i'$ uniquely by induction.
For each fixed prefix $\mathbf i|_n$, the map
$i_{n+1}\mapsto i'_{n+1}$ is a translation modulo $p$. Thus the map
$\mathbf i\mapsto\mathbf i'$ permutes the cylinders of each length and
preserves $\mathbb P$, since each cylinder of length $n$ has measure $p^{-n}$.
\end{proof}

\subsection{A weighted central limit theorem}\label{app:weighted-clt}

Let \(\beta_+,\beta_-\) and \(K\) be as in
\S\ref{conj:setup}. For \(z\sim m_K\), the coordinates \(z_j\) are
pairwise independent and uniform on \(\mathbb T\) by Lemma~\ref{conj:common}.

\begin{lemma}\label{conj:weighted-clt}
Let \(g\in L^2(\mathbb T)\) be real-valued, nonzero and of mean zero.
For a finitely supported real sequence \(a=(a_j)_{j\in\mathbb Z}\), put
\(S_a(z)=\sum_j a_jg(z_j)\).
Then, as \(\|a\|_2\to\infty\) with \(\|a\|_\infty\le1\),
\[
 \frac{S_a}{\|g\|_2\|a\|_2}
 \xrightarrow{\ \mathrm{law}\ }\mathcal N(0,1)
 \qquad\text{under \(m_K\).}
\]
In particular, for every fixed \(A>0\),
\[
 \sup_{y\in\mathbb R}m_K\{z:|S_a(z)-y|\le A\}\longrightarrow0.
\]
\end{lemma}

\begin{proof}
Normalize \(\|g\|_2=1\). Put \(w=a/\|a\|_2\),
\(\delta=\|w\|_\infty\le\|a\|_2^{-1}\to0\) and \(X(f)=\sum_j w_jf(z_j)\).
Let \(p\) be a real trigonometric polynomial with
\(\|p\|_2=1\) and \(F=\operatorname{supp}\widehat p\subset\mathbb Z\setminus\{0\}\).
By Haar orthogonality,
\[
 \mathbb E X(p)^r
 =\sum_{\substack{j\in\mathbb Z^r,\ m\in F^r\\
                  \sum_{i=1}^r m_i\beta_+^{j_i}=0}}
   \prod_{i=1}^r w_{j_i}\widehat p(m_i)\qquad(r\ge1).
\]
For \(q\ge2\), let \(\mathcal R_q\) consist of the
\((h,m)\in\mathbb Z^q\times F^q\) satisfying
\[
 \max_i h_i=0,\qquad \sum_{i=1}^q m_i\beta_+^{h_i}=0,\qquad
 \sum_{i\in I}m_i\beta_+^{h_i}\ne0
 \quad(\varnothing\ne I\subsetneq\{1,\ldots,q\}).
\]
Then \(\#\mathcal R_q<\infty\). Otherwise take distinct
\((h^{(n)},m)\in\mathcal R_q\) with \(m\) fixed. Along a subsequence,
for some \(\varnothing\ne I\subsetneq\{1,\ldots,q\}\),
\[
 \begin{gathered}
 h_i^{(n)}=h_i\quad(i\in I),\qquad h_i^{(n)}\to-\infty\quad(i\notin I),\\
 0=\lim_{n\to\infty}\sum_{i=1}^q m_i\beta_+^{h_i^{(n)}}
 \overset{|\beta_+|>1}{=}\sum_{i\in I}m_i\beta_+^{h_i}\ne0.
 \end{gathered}
\]
Each relation \(\sum_{i=1}^r m_i\beta_+^{j_i}=0\) admits
a partition \(\pi\) of \(\{1,\ldots,r\}\) such that
\(\bigl((j_i-\max_{\ell\in B}j_\ell)_{i\in B},(m_i)_{i\in B}\bigr)
\in\mathcal R_{\#B}\) for \(B\in\pi\). By H\"older's inequality,
\[
 T_q:=\sum_{(h,m)\in\mathcal R_q}\sum_{j\in\mathbb Z}
 \prod_{i=1}^q|w_{j+h_i}\widehat p(m_i)|
 \le\#\mathcal R_q\sum_j|w_j|^q
 \ll_{q,p,\beta_+}\delta^{q-2}.
\]
Partitions with \(2\#\pi<r\) contribute in absolute value at most
\[
 \sum_{2\#\pi<r}\prod_{B\in\pi}T_{\#B}
 \ll_{r,p,\beta_+}\sum_{2\#\pi<r}\delta^{r-2\#\pi}\ll_r\delta.
\]
Since \(\beta_+^j\notin\mathbb Q\) for \(j\ne0\),
\(\mathcal R_2=\{((0,0),(m,-m)):m\in F\}\), so
\(T_2=\sum_{j,m}w_j^2|\widehat p(m)|^2=1\).
Each pairing of \(2k\) factors contributes \(T_2^k\) and is unique if the
\(k\) pair indices are distinct. The overcount per pairing is at most
\[
 \sum_{\substack{j_1,\ldots,j_k\in\mathbb Z\\
 \#\{j_1,\ldots,j_k\}<k}}\prod_{\ell=1}^k w_{j_\ell}^2
 \le\binom{k}{2}\sum_j w_j^4\le\binom{k}{2}\delta^2.
\]
Hence
\[
 \mathbb E X(p)^r
 =\begin{cases}
 0 & r\text{ odd},\\
 (2k)!/(2^kk!) & r=2k
 \end{cases}
 +O_{r,p,\beta_+}(\delta)
 \longrightarrow\mathbb E G^r,\qquad G\sim\mathcal N(0,1).
\]
Thus \(X(p)\xrightarrow{\mathrm{law}}G\) by the method of moments.
By pairwise independence,
\[
 \begin{aligned}
 \|X(g-p)\|_{L^2(m_K)}^2
 &=\sum_j w_j^2\|g-p\|_2^2=\|g-p\|_2^2,\\
 \limsup_{\|a\|_2\to\infty}
 \left|\mathbb E e^{itX(g)}-e^{-t^2/2}\right|
 &\le |t|\,\|g-p\|_2\xrightarrow[p\to g\ \mathrm{in}\ L^2]{}0.
 \end{aligned}
\]
Thus \(H_a(x):=m_K\{X(g)\le x\}\to\Phi(x):=\mathbb P(G\le x)\)
uniformly in \(x\), and
\[
 \sup_y m_K\{z:|S_a(z)-y|\le A\}
 \le 2\|H_a-\Phi\|_\infty+\frac{2A}{\sqrt{2\pi}\,\|a\|_2}\longrightarrow0.
 \qedhere
\]
\end{proof}

\end{document}